\documentclass[11pt]{amsart}

\usepackage{amscd,amsmath,latexsym,amsthm,amsfonts,amssymb,graphicx,color,geometry,hyperref}
\usepackage[utf8]{inputenc}
\usepackage{biblatex}
\usepackage{mathrsfs}
\usepackage{amsthm,amstext}  %
\usepackage{nicefrac}
\usepackage{comment}
\usepackage[all]{xy}
\usepackage[normalem]{ulem}
\usepackage{xcolor}
\usepackage{enumitem}
\usepackage{thmtools}
\usepackage{tikz}
\usetikzlibrary{automata}
\usetikzlibrary{arrows.meta, positioning}
\usepackage[noabbrev]{cleveref}			
\usepackage{xfrac}
\newtheorem{definition}{Definition}[section]
\theoremstyle{plain}
\newtheorem{theorem}[definition]{Theorem}
\newtheorem{proposition}[definition]{Proposition}
\newtheorem{lemma}[definition]{Lemma}

\newtheorem{corollary}[definition]{Corollary}

\theoremstyle{remark}
\newtheorem{remark}[definition]{Remark}
\newtheorem{example}[definition]{Example}

\newcommand{\Hil}{\mathcal{H}}
\newcommand{\BH}{\mathcal{B}(\Hil)}
\newcommand{\X}{\mathcal{X}}
\newcommand{\J}{\mathcal{J}}
\newcommand{\Y}{\mathcal{Y}}
\newcommand{\Z}{\mathcal{Z}}
\newcommand{\M}{\mathcal{M}}
\newcommand{\N}{\mathcal{N}}
\newcommand{\BX}{\mathcal{B}(\X)}
\newcommand{\BY}{\mathcal{B}(\Y)}
\newcommand{\BZ}{\mathcal{B}(\Z)}
\newcommand{\IX}{\mathcal{I}(\X)}
\newcommand{\KP}{\mathrm{KP}}

\newcommand{\slfrac}[2]{%
  \raisebox{0.3ex}{$\textstyle #1$}%
  \mkern-2mu/\mkern-2mu%
  \raisebox{-0.3ex}{$\textstyle #2$}%
}

\begin{document}
\title[]{On operators for which positive shadowing and hyperbolicity coincide}

\author{
Willian Hans Goes Corrêa
\and
Ben-Hur Eidt 
 \and
Osmar R. Severiano 
}

\address[W. H. G. Corrêa]{ICMC, Universidade de São Paulo, São Carlos, Brazil, 13566-590.}
\thanks{Willian Hans Goes Corrêa was supported by São Paulo Research Foundation (FAPESP), under grants 2023/06973-2 and 2023/12916-1, and by National Council for Scientific and Technological Development - CNPq - Brazil, under Grant 304990/2023-0.}

\address[B. H. Eidt]{CFM, Universidade Federal de Santa Catarina, Florianópolis, 88040-900} 
\thanks{Ben-Hur Eidt was supported by the São Paulo Research Foundation (FAPESP), Brasil. Process Number 2024/14727-4}

\address[O. R. Severiano]{ICEx, Universidade Federal de Minas Gerais, Belo Horizonte, Brazil, 31270-901.}

\begin{abstract}
We show that for several families of operators on Banach spaces the notions of positive shadowing and hyperbolicity coincide, generalizing some known results. For many classical Banach spaces, we deduce that the ideal of inessential operators is the largest ideal for which these two concepts are the same. We also provide results showing a very broad behavior of those ideals for the general Banach space setting. In particular, we characterize the spaces for which positive shadowing and hyperbolicity are equivalent, and give an example of a Banach space with infinitely many ideals where the equivalence holds, but failing to have a largest ideal with that property.
\end{abstract}

\maketitle



\section{Introduction}


The modern systematic study of linear dynamics arises as a branch of functional analysis after the work of C. Kitai \cite{Kitai_origins}. Since then, many notions from dynamical systems have been studied or adapted to the linear setting. In the process, connections with other areas, such as the geometry of Banach
spaces, ergodic theory, number theory, and the theory of Banach lattices, have come to light \cite{bayart2009dynamics, Eisner_book2015, grosse2011linear}. That was the case for the notion of shadowing, which comes from the works of Sina\u{\i} \cite{Sinai} and Bowen \cite{Bowen}, and was studied by Ombach in \cite{Ombach}. A structured study of this property in
the linear setting appeared in \cite{Bernardes-Cirilo}. 

By an operator we mean from now on a bounded linear operator $T: \X \to \X$ where $\X$ is a complex Banach space. If $T$ is an operator (not necessarily invertible) it is possible to define the notion of positive shadowing. If the operator is invertible, there is also the definition of shadowing. 
In \cite[Theorem 1]{Bernardes_Alfred_Shadowing2024}, Bernardes and Peris showed that these two notions coincide when the operator is invertible (and they are also equivalent to a property called finite shadowing). Another important concept that can be defined for any operator is hyperbolicity (see the next section for all these definitions).

Nowadays it is well known that every hyperbolic operator has the positive shadowing property \cite[Theorem 13]{Bernardes-Cirilo} and that the converse is not true. The first example was given in \cite[Theorem B]{Bernardes-Cirilo} and consists of some (invertible) weighted shifts on $\ell^p(\mathbb{Z})$ ($1 \leq p < \infty$) or $c_0(\mathbb{Z})$. In \cite[Theorem 1]{Bernardes_Messaoudi_shadowingprincipal}, Bernardes and Messaoudi proved that for an invertible operator $T$ in a Banach space, $T$ is hyperbolic if and only if $T$ has the shadowing property and is expansive. Thus, the known examples in $\ell^p(\mathbb{Z})$ and $c_0(\mathbb{Z})$ lack expansivity. For a not necessarily invertible operator $T$ we have the following result: $T$ is hyperbolic with spectrum contained in $\mathbb{C}\backslash \overline{\mathbb{D}} $ if and only if $T$ is positively expansive and has the positive shadowing property (see \cite[Proposition 5]{Bernardes_Messaoudi_shadowingprincipal}). In particular, the noninvertible case is more delicate because the known characterization concerns only certain specific hyperbolic operators (those whose spectra lie outside $\overline{\mathbb{D}}$).

Although positive shadowing does not imply hyperbolicity in general, the
implication holds for certain families of operators in $\BX$. Indeed, compact and normal operators are examples of families for which positive shadowing implies hyperbolicity \cite{Bernardes-Cirilo}. For normal operators, Mazur established the equivalence between hyperbolicity and shadowing \cite[Theorem 1]{Mazur_2000}. We also mention the recent work of Pituk \cite{Pituk}, which provides a complete characterization of shadowing for invertible operators on Hilbert spaces in terms of the right spectrum of $T$. 

Inspired by all these previous works, we study in this manuscript some spectral properties of operators with positive shadowing in Banach spaces and apply them to obtain results concerning families of operators for which positive shadowing and hyperbolicity are equivalent concepts. We propose the following terminology: we will say that a family $\mathcal{F} \subseteq \BX$ is SH-rigid (from Shadowing and Hyperbolic) if every element of $\mathcal{F}$ with the positive shadowing property is also hyperbolic.

Our approach emphasizes the geometry of Banach spaces, in contrast to the
approach taken in much of the literature on shadowing. More specifically, we investigate how
properties of the underlying space $\X$ are related to positive shadowing and hyperbolicity of
operators $T \in \BX$.


The paper is organized as follows. In Section \ref{section 2} we fix the notation and introduce the main concepts. We begin Section \ref{section 3} by establishing spectral properties of operators with positive shadowing. We apply these results to study several families of operators and some examples concerning classical spaces and operators. In particular, we show that the following families $\mathcal{F}$ are SH-rigid:

\begin{itemize}
    \item $\mathcal{F}$ is the family of paranormal operators on any Banach space.
    \item $\mathcal{F}$ is the family of multiplication operators on the Hardy spaces $H^p$.
    \item $\mathcal{F}$ is the family of complex symmetric operators on a separable Hilbert space.
\end{itemize}

In Section \ref{section 4}, we study families that are ideals of $\BX$. In particular, we show that the ideal of inessential operators is SH-rigid. Since for many examples the ideal of inessential operators is very large, we obtain results concerning ideals which are maximal with respect to the property of SH-rigidity. More precisely, we will show that for $\X = \ell^p$, $L^p$ ($1  \leq p < \infty$), $c_0$, $Z_2$, $C[0,1]$, $H^p$ ($1 < p < \infty)$ the ideal of inessential operators contains every SH-rigid ideal of $\BX$.

In Section \ref{section 5} we will study the Banach spaces $\X$ for which  $\BX$ is SH-rigid, that is, for such spaces, positive shadowing and hyperbolicity are equivalent for all $T \in \BX$. We present examples of infinite-dimensional Banach spaces with this exotic property. Our main result of the section asserts that $\BX$ is SH-rigid if and only if $\X$ is Hopfian. The key ingredient in its proof is a sufficient condition for positive shadowing on Banach spaces.

Finally, in Section \ref{section 6} we study the ``intermediate case" between Sections \ref{section 4} and \ref{section 5}. More precisely, we will show that the existence of a proper SH-rigid ideal, strictly containing $\mathcal{I}(\X)$, is possible. We also present a Banach space for which there is no
largest SH-rigid ideal.

\section{Notation and background}\label{section 2}

 As usual, $\mathbb{C}$ denotes the field of complex numbers, $\mathbb{T} := \{ z \in \mathbb{C} \ | \ |z| = 1 \}$ and $\mathbb{N}_0= \{0, 1,2,3, \ldots \}$. The spaces $\ell^p(\mathbb{N})$ and $c_0(\mathbb{N})$ will be denoted simply by $\ell^p$ and $c_0$. For spaces of two-sided sequences, we use the notation $\ell^p(\mathbb{Z})$ and $c_0(\mathbb{Z})$. We will write $(x_n)_{n \in \mathbb{N}_0} = (x_n)_n$. In addition to the sequence spaces mentioned above, we assume that the reader is familiar with $L^p[0,1]$ and $C[0,1]$. We briefly recall two further Banach spaces that will be used throughout the paper.
\begin{itemize}
\item  \textbf{The Hardy space $H^p$.} Let $\mathbb{D}$ be the open unit disk. For $1\leq p<\infty,$ the Hardy space  $H^p$  consists of all holomorphic functions $f$ on $\mathbb{D}$ such that
\begin{align}\label{norm-hardyp}
\|f\|_{H^p}= \left(\lim_{r \to 1^{-}} \frac{1}{2\pi} \int_{0}^{2\pi} |f(r e^{i \theta} )|^p d\theta\right)^{1/p}<\infty.
\end{align}
The Hardy space $H^{\infty}$ consists of all holomorphic functions $f$ on $\mathbb{D}$ for which
\begin{align}\label{norm-hardy}
\|f\|_{H^{\infty}}=\sup\{|f(z)|:z\in \mathbb{D}\}<\infty.
\end{align}
 It is well known that $H^p$ and $H^{\infty}$ are Banach spaces when endowed with the norms \eqref{norm-hardyp} and \eqref{norm-hardy}, respectively. Among them, the only Hilbert space is $H^2.$ See \cite{Duren, Survey_Vukotic_HP_2003} for more information about the Hardy spaces.

\item  \textbf{ The Kalton-Peck space $Z_2$.} Let $\KP: \ell^2 \to \ell^{\infty}$ be defined by $$(\KP(x))_n = 2x_n \log \left( \frac{|x_n|}{\|x\|_2} \right)$$
with the convention that $0 \log 0 = 0$ and $KP(\mathbf{0}) = \mathbf{0}$. The Kalton-Peck space $Z_2$ is defined by
$$Z_2 = \{ (y,x) \in \ell^{\infty} \times \ell^2 \ | \ y - \KP x \in \ell^2 \} $$
and is endowed with the quasinorm $\|(y,x)\|_{Z_2} = \|y - \KP x \|_2 + \|x\|_2.$ This space first appeared in \cite{KP}, and it is known that this quasinorm is equivalent to a norm and that $Z_2$ is a Banach space. See \cite{OpTheoryinZ2_2025} and the references therein for more information about $Z_2.$
\end{itemize}

Throughout this paper, $\X$ and $\Y$ denote Banach spaces over $\mathbb{C}$. The open ball of $\X$ with radius $r > 0$ is $B_{\X}(\mathbf{0},r)=\{x\in \X \ | \ \|x\|<r\}$. The space of operators from $\X$ to $\Y$ is denoted by $\mathcal{B}(\X, \Y)$ and we write $\mathcal{B}(\X, \X) = \BX$. As stated in the introduction, all operators are assumed to be bounded and linear. The symbol $\Hil$ always denotes a Hilbert space. For $T \in \BX$ we write $N(T)$ for its kernel and $R(T)$ for its range. The Banach adjoint of $T \in \BX$ is the operator $T^* \in B(\X^*)$ defined by $T^*f = f \circ T$.

Recall that $T \in \BX$ and $S \in \BY$ are called similar if there exists an invertible operator $U: \X \to \Y$ such that $S = U \circ T \circ U^{-1}$. We will write $\X \simeq \Y$ if there exists an isomorphism between $\X$ and $\Y$. For a fixed isomorphism $U: \X \to \Y$ it is easy to check that the induced map $\Phi_U: \BX \to \BY$ given by $\Phi_U(T) = U \circ T \circ U^{-1}$ is a (unital) Banach algebra isomorphism. In particular, $\Phi_U$ defines a bijection between the family of closed two-sided ideals of $\BX$ and the family of closed two-sided ideals of $\BY$.

We denote by $T^{\dagger}$ the Hilbert adjoint of $T\in \mathcal{B}(\mathcal{H})$. The relation between the Banach adjoint and the Hilbert adjoint is given by $T^*=\mathcal{U}\circ T^\dagger \circ \mathcal{U}^{-1};$ that is, 
\[
\xymatrix{
\Hil \ar[r]^{T^\dagger } \ar[d]_{\mathcal{U}} & \Hil \ar[d]^{\mathcal{U}} \\
\Hil^* \ar[r]_{T^*}  & \Hil^* 
}
\]
where $\mathcal{U}: \Hil \to \Hil^*$ is the (conjugate-linear) isometric invertible map defined by $\mathcal{U}(x)=\langle \cdot, x\rangle$ (this follows from the Riesz Representation theorem).


\subsection{Spectral and Fredholm theory} 
Let $T \in \BX$. As usual, the set $\sigma(T)=\{  \lambda \in \mathbb{C} \ | \ T-\lambda I \ \text{is not invertible} \}$ is the spectrum of $T$ and the set $\rho(T) = \mathbb{C} \setminus \sigma(T)$ is the resolvent of $T$. The point spectrum of $T$ is defined as $\sigma_p(T) = \{\lambda \in \mathbb{C} \ | \ T - \lambda I \textrm{ is not injective} \}$ and the right spectrum of $T$ is defined as $\sigma_r(T)=\{\lambda \in \mathbb{C} \ | \ T-\lambda I \ \text{is not right invertible} \}$. Moreover, the set  $$\sigma_{ap}(T)=\{\lambda \in \mathbb{C} \ | \  \exists \ (x_n)_n \subseteq X \textrm{ such that } \|x_n\| = 1 \textrm{ for all } n \textrm{ and } \|(T - \lambda I)x_n \| \to 0 \}$$ is the approximate point spectrum of $T$. 

We will use the following relation between the various parts of the spectrum:
\begin{align}\label{aux1}
    \sigma(T) = \sigma_p(T^*) \cup \sigma_{ap}(T).
\end{align}
The inclusion $``\supseteq"$ is well known. For the reverse inclusion, take $\lambda \in \sigma(T)$. If $\lambda \in \sigma_{ap}(T)$ we are done. Otherwise by \cite[Proposition 6.4, Ch. VII]{Conway_book_FA} we have that $N(T - \lambda I) = \{\mathbf{0}\}$ and $R(T - \lambda I)$ is closed. Notice that $R(T - \lambda I)$ cannot be dense; otherwise, $\lambda \in \rho(T)$. Therefore, by the Hahn-Banach theorem, $T^* - \lambda I$ is not injective which means that $\lambda \in \sigma_p(T^*)$ as desired.

\begin{definition} \normalfont An operator $T \in \mathcal{B}(\X, \Y)$ is called a Fredholm operator if $N(T)$ is finite dimensional and the quotient space $\slfrac{\Y}{R(T)}$ is finite dimensional.   
\end{definition} 

The latter condition in the definition above implies that every Fredholm operator has closed range. The index of a Fredholm operator $T$, denoted by $i(T)$, is defined by

$$i(T) = \dim N(T) - \dim \slfrac{\Y}{R(T)}.$$

If $T \in \BX$ is Fredholm and $S \in \BY$ is similar to $T$ then $S$ is also Fredholm. This follows immediately from the fact that every
isomorphism is Fredholm and from the index theorem \cite[Theorem 4.43]{Aliprantis_Abramovich_Optheory_2002}. It is clear from the definition that, if $T \in \mathcal{B}(\X, \Y)$ is a Fredholm operator and $i(T) = k$ (where $k \in \mathbb{Z} )$, then, for any $\lambda \in \mathbb{C} \setminus \{0\}$ the operator $\lambda T$ is Fredholm and $i(\lambda T) = k$. We also recall that $T \in \mathcal{B}(\X, \Y)$ is called lower semi-Fredholm if $T$ has closed range and $\dim \slfrac{\Y}{R(T)} < \infty$. In that case, the definition of $i(T)$ is the same with the standard conventions about infinity.

\begin{definition} \normalfont We say that $T \in \mathcal{B}(\X, \Y)$ is:
\begin{itemize}
    \item inessential if $I_{\X}  - ST$ is Fredholm for all $S \in \mathcal{B}(\Y, \X)$.
    \item strictly singular if there is no infinite-dimensional closed subspace $\Z$ of $\X$ such that $T_{|\Z}: \Z \to T(\Z)$ is an isomorphism.
    \item  weakly compact if for every bounded sequence $(x_n)_n \subseteq \X$ the sequence $(Tx_n)_n$ has a weakly convergent subsequence in $\Y$.
\end{itemize}
\end{definition}


The symbols $\mathcal{I}(\X, \Y)$, $\mathcal{SS}(\X, \Y)$ and $\mathcal{W}\mathcal{K}(\X, \Y)$ denote, respectively, the sets of all inessential, strictly singular and weakly compact operators from $\X$ to $\Y$. The set of all compact operators from $\X$ to $\Y$ is denoted by $\mathcal{K}(\X, \Y$).

When $\X = \Y$, we simply write $\mathcal{I}(\X)$, $\mathcal{SS}(\X)$ and $\mathcal{W}\mathcal{K}(\X)$ and $\mathcal{K}(\X)$. These four families are closed two-sided ideals of $\BX$. From now on, by an ideal we mean a closed two-sided ideal. We also recall the well-known inclusions \cite{Aliprantis_Abramovich_Optheory_2002}, \cite{Fredholm_book_Aiena} 

$$\mathcal{K}(\X, \Y) \subseteq \mathcal{SS}(\X, \Y) \subseteq \mathcal{I}(\X, \Y)$$
and point out the following important fact: if $U \in \mathcal{B}(\X, \Y)$ is Fredholm and $T \in \mathcal{B}(\X, \Y)$ is inessential then $U + T$ is Fredholm and $i(U + T) = i(U)$ (see \cite[Remark 2.3, (iii)]{terHorst_Lausten_G_is_reflexive}).


\subsection{Positive shadowing property and hyperbolicity} We now introduce the main dynamical concepts used in this paper.

\begin{definition} \normalfont Let $\delta>0.$ By a $\delta$-pseudo-orbit of $T\in \mathcal{B}(\X),$ we mean a sequence $(x_n)_n$ in $\X$ such that
\begin{align*}
\|Tx_n-x_{n+1}\|\leq \delta, \quad \ \text{for all} \ n\in \mathbb{N}_0.
\end{align*}
\end{definition}

\begin{definition} \normalfont We say that $T\in \mathcal{B}(\X)$  has the positive shadowing property if for every $\varepsilon>0$ there exists $\delta>0$ such that every $\delta$-pseudo-orbit $(x_n)_{n}$ of $T$ is $\varepsilon$-shadowed by a orbit of $T,$ that is, there exists $ x \in \X$ such that 
\begin{align*}
\|T^nx-x_n\|\leq \varepsilon \quad \ \text{for all} \ n\in \mathbb{N}_0.
\end{align*}
\end{definition}

As usual, for an invertible operator, we define the notion of shadowing simply by replacing the set $\mathbb{N}_0$ by the set $\mathbb{Z}$ in the definition  of positive shadowing. The notions of shadowing and positive shadowing  coincide for invertible operators on Banach spaces \cite[Theorem 1]{Bernardes_Alfred_Shadowing2024}. 

\begin{definition} \normalfont
    We say that $T \in \BX$ is hyperbolic if $\sigma(T) \cap \mathbb{T} = \emptyset.$
\end{definition}

\begin{definition}\label{def GH} \normalfont We say that $T\in \mathcal{B}(\mathcal{X})$ is generalized hyperbolic if there exists  a direct sum decomposition $\X= \M \oplus \N $ where $\M$ and $\N$ are closed subspaces of $\X$ with the following properties
\begin{enumerate}
    \item $T(\M) \subset \M$ and $r(T_{|\M}) < 1;$
    \item $T|_{\N}: \N \to T(\N)$ is bijective, $T(\N)$ is closed, $\N \subset T(\N)$ and $r( ((T{_{|\N}})^{-1})_{|\N}) < 1. $
\end{enumerate}
\end{definition}

The notion of generalized hyperbolicity extends that of hyperbolicity and helps us construct nonhyperbolic operators with the shadowing property. Indeed, the relation between these concepts is given by 

\begin{center}
    hyperbolic $\implies$ generalized \,\ hyperbolic $\implies$ positive shadowing.
\end{center}

The first implication can be found in \cite[Theorem 13]{Bernardes-Cirilo}, while the second is \cite[Proposition 19]{Bernardes_Messaoudi_shadowingprincipal}. Let us recall also the following terminology proposed in the introduction:

\begin{definition} \normalfont
     A family $\mathcal{F} \subseteq \BX$ is called SH-rigid if every operator belonging to $\mathcal{F}$ which has the positive shadowing property is hyperbolic. 
\end{definition}

Since hyperbolic operators always have positive shadowing, SH-rigid families are exactly the families of operators for which the positive shadowing property and hyperbolicity are the same concept. The family $\mathcal{F}$ of weighted shifts on $\ell^p(\mathbb{Z})$ ($1 \leq p < \infty)$ or $c_0(\mathbb{Z})$ is not SH-rigid \cite[Theorem B]{Bernardes-Cirilo} nor is the family of composition operators on the Hardy-Hilbert space $H^2$ (see Remark \ref{Multiplication x Composition}). The ideal of compact operators $\mathcal{K}(\X)$ is SH-rigid \cite[Theorem 15]{Bernardes-Cirilo} as well as the family of normal operators on a Hilbert space \cite[Theorem 30]{Bernardes-Cirilo}.

It is immediate from the definition that if $\mathcal{F}$ is SH-rigid then every family $\mathcal{F}_0 \subseteq \mathcal{F}$ is also SH-rigid. The following example, which we will use later, is adapted from \cite[Theorem B]{Bernardes-Cirilo}.

\begin{example}\label{exemplo com c_0(N)} Consider the backward shift $B: c_0 \to c_0$ given by $B(x_1, x_2, x_3, \ldots) = (x_2, x_3, \ldots)$ and let $T = 2B$. It follows that $T$ is not hyperbolic (for example, $1 \in \sigma_p(T) \subseteq \sigma(T)$). Moreover, $T$ is generalized hyperbolic. Indeed, consider $M = \mathrm{span}\{e_1\}$ and $N = \overline{ \textrm{span}\{e_n \ | \ n \geq 2 \} }$. It is well known that $c_0=\M \oplus \N$ and $T_{|\M} = 0$ so that the first item of Definition \ref{def GH} is immediate. It is not hard to see that $T(\N) = c_0$ and $T_{|\N}: \N \to c_0$ is a bijection with inverse given by $(T_{|\N})^{-1} = S: c_0 \to \N$ where $S(x_1, x_2, x_3, \ldots) = (0, \frac{x_1}{2}, \frac{x_2}{2}, \ldots).$ Iterating the expression for $S$ we obtain that 
$$S^n(x) = \left( 0, \ldots, 0, \frac{x_1}{2^n}, \frac{x_2}{2^n}, \ldots\right)$$
where the last $0$ occurs in the $n$-th coordinate. Therefore $\|S^nx\|_{\infty} \leq 2^{-n} \|x\|_{\infty}$ for all $x \in c_0$ (and thus for all $x \in \N$). The spectral radius formula implies that $r(S_{|\N}) \leq \frac{1}{2}$ so that the second item of Definition \ref{def GH} follows. We conclude that $T$ is generalized hyperbolic and therefore has the positive shadowing property. In particular, the family $\mathcal{F} = \{ \lambda B \ | \ \lambda \in \mathbb{C} \}$ is not SH-rigid. The same construction works if we replace $c_0$ by $\ell^p$ for $1 \leq p < \infty$.
\end{example}

Recall that similar operators have the same spectra; therefore hyperbolicity is invariant under similarity. Positive shadowing is also invariant under similarity \cite[Proposition 2.3]{Shadowing_of_CO_onH2}. These facts yield the
following elementary proposition relating SH-rigid families on isomorphic Banach spaces.


\begin{proposition}\label{SH-rigidity under canonical map}
    Suppose that $\X \simeq \Y$ and let $U$ be such an isomorphism. The induced map $\Phi = \Phi_U : \BX \to \BY$ preserves SH-rigid families. More precisely:

    $$\mathcal{F} \subseteq \BX \textrm{ is SH-rigid } \Longleftrightarrow \Phi(\mathcal{F}) \subseteq \BY \textrm{ is SH-rigid }.$$
    Moreover, $\Phi(\mathcal{I}(\X)) = \mathcal{I}(\Y)$.\footnote{The analogous statement holds for $\mathcal{K}(\X)$ and $\mathcal{SS}(\X)$, but we do not need this fact.}
\end{proposition}
\begin{proof}
    To prove $(\Rightarrow)$, consider $S \in \Phi(\mathcal{F})$ with the positive shadowing property. It is clear that $S = \Phi(T) = U \circ T \circ U^{-1}$ for certain $T \in \mathcal{F}$. Since $T$ is similar to $S$, it follows that $T$ has the positive shadowing property and therefore $T$ is hyperbolic because $\mathcal{F}$ is SH-rigid. By similarity, $S$ is also hyperbolic. The converse is analogous.

    
    For the second claim, let $T \in \mathcal{I}(\X)$. For every $S \in \BY$, we have
   \begin{align*}
       I_{\Y} - S \Phi(T) & = U \circ I_{\X} \circ U^{-1} - S \circ U \circ T \circ U^{-1} \\
       & = U ( I_{\X} - U^{-1} S \circ U \circ T) U^{-1}. 
   \end{align*}
   Since $T$ is inessential, $I_{\X} - U^{-1} \circ S \circ U \circ T$ is Fredholm. The inclusion follows from the invariance of the Fredholm class under similarity. The other inclusion is analogous.
\end{proof}

\section{Concrete examples of SH-rigid families}\label{section 3}

This section is dedicated to presenting new examples of SH-rigid families, in addition to those found in \cite{Bernardes-Cirilo}. We also present some examples.

\subsection{A general result}

We begin by connecting the positive shadowing property of $T$ with some specific perturbations of $T^*$. To do that, we will use the following result:

\begin{theorem}\label{Resumão!}
 Let $T \in \BX$. If $T$ has the positive shadowing property, then for every $\lambda \in \mathbb{T}$ it holds that:
 \begin{itemize}
    \item $R(T - \lambda I) = \X$;
    \item $T^* - \lambda I$ is bounded below;
     \item $N(T^* - \lambda I) = \{\mathbf{0}\}$;
     \item $R(T^* - \lambda I)$ is closed.
 \end{itemize} 
 
\end{theorem}
\begin{proof}
    Notice that the first item is equivalent to the second and implies the other. The first item is a result from \cite[Theorem 2.4]{PitukDrag2026TAMS} (see also \cite[Proposition 4.6]{2026_Messaoudietall}).
\end{proof}


Despite the short derivation above, we also provide a direct proof of the theorem using only ``elementary" arguments. We will need the following lemma whose proof for invertible operators \cite[Lemma 10]{Bernardes-Cirilo} carries over, replacing $\mathbb{Z}$ by $\mathbb{N}$, for the noninvertible case.

\begin{lemma}\normalfont \cite[Lemma 10]{Bernardes-Cirilo} \label{positiveshadowingcriteria1} (Positive shadowing version). An operator $T$ on a Banach space $\X$ has the positive shadowing property if and only if there is a constant $K > 0$  such that for every bounded sequence $(z_n)_{n \in \mathbb{N}_0} \subseteq \X$ there is a sequence $(y_n)_{n \in \mathbb{N}_0} \subseteq \X$ such that 

$$\sup\limits_{n \in \mathbb{N}_0} \|y_n\| \leq K \sup\limits_{n \in \mathbb{N}_0} \|z_n\| \,\ \,\ \textrm{ and } \,\ \,\ \,  y_{n + 1} = Ty_n + z_n \,\ \,\ \,\ \forall n \in \mathbb{N}_0.$$
\end{lemma}


\begin{theorem} \label{shadowingreflexive}
If $T\in \BX$ has the positive shadowing property, then $T^*- \lambda I$ is bounded below for every $\lambda \in \mathbb{T}.$
\end{theorem}


\begin{proof}

Let $T \in \BX$ with the positive shadowing property, and fix $\lambda \in \mathbb{T}$. We claim that there exists $K > 0$ such that for each $z \in \X$, there exists a sequence $(v_m)_m \subseteq \X$ (depending on $z$) such that $(T - \lambda I)v_m \to - z$ and $\|v_m\| \leq K\|z\|$.

Let $K$ be the constant of the above lemma. Considering $z_n = \lambda^n z$ we deduce the existence of a sequence $(y_n)_n \subseteq \X$ such that $\|y_n\| \leq K \|z\|$ and $y_{n + 1} = Ty_n + \lambda^n z$ for all $n \in \mathbb{N}_0$. The sequence $(u_n)_n$ defined by $u_n = \lambda^{-n} y_n$ satisfies $\|u_n\| \leq K\|z\|$ and
\begin{align}\label{Aux10}
   \lambda u_{n + 1} - T u_n = \lambda^{-n} y_{n + 1} - \lambda^{-n} Ty_n = z.
\end{align}

Consider the Cesàro means of $(u_n)_n$. More precisely, for each $m \in \mathbb{N}_0$, define

$$v_m = \frac{1}{m + 1} \left( \sum\limits_{n = 0}^{m} u_n \right).$$
The sequence $(v_m)_m$ is bounded with $\|v_m\| \leq K\|z\|$. Using (\ref{Aux10}) we have

\begin{align*}
     (T - \lambda I)v_m & = \frac{1}{m + 1} \left( \sum\limits_{n = 0}^{m} Tu_n - \lambda u_n \right)  =   - z  + \frac{\lambda}{m + 1}(  u_{m + 1} -  u_0).
\end{align*}
Since $(u_n)_n$ is bounded, the above equality implies that $(T - \lambda I)v_m \to -  z$ in norm. This proves the claim.

Now fix an arbitrary $f \in \X^*$ and $z \in \X$, and let $(v_m)_m$ be the sequence constructed above. Notice that
$$| f ((T - \lambda I)v_m) | = |((T - \lambda I)^*f) v_m | \leq \|(T^* - \lambda I)f \|\|v_m\| \leq K  \|(T^* - \lambda I)f\| \|z\|.$$
Letting $m \to \infty$ it follows that $|f(-z)| \leq K  \|(T^* - \lambda I)f\| \|z\|$ and by taking the supremum over all $\|z\| \leq 1$ we have $\frac{1}{K} \|f\| \leq  \|(T^* - \lambda I) f\|$ as desired.
\end{proof}

We present now some examples.

\begin{example}[Cesàro operator]\label{Cesaro não tem shadowing} For $1<p< \infty,$  the mapping $\mathcal{C}: \ell^p \to \ell^p$ defined by
\begin{align*}
\mathcal{C}(x_1, x_2, x_3, \ldots) = \left(x_1, \frac{x_1 + x_2}{2}, \frac{x_1 + x_2 + x_3}{3}, \ldots \right), \quad (x_1, x_2, x_3, \ldots)\in \ell^p, 
\end{align*}
 is called the Cesàro operator. It is well known that $\mathcal{C}\in \mathcal{B}(\ell^p)$ (see the discussion in  \cite[p. 109]{Book_Mashreghi_and_Ross}). Clearly $R := \mathcal{C} - I$ is not surjective. From Theorem \ref{Resumão!} we deduce that $\mathcal{C}$ does not have the positive shadowing property.

In \cite{Gonzalez}, González showed that for each $\lambda \in A:= \{z\in \mathbb{C}| \ |z-\frac{q}{2}|=\frac{q}{2}\}$, where $q=\frac{p}{p-1}$, the operator $\mathcal{C}-\lambda I$ is injective with dense, nonclosed range. Notice that $ A\cap \mathbb{T}$ is nonempty: indeed, a computation shows that this set consists precisely of the complex numbers $\frac{1}{2r} \pm i \sqrt{1 - \frac{1}{4r^2}}$ where $r = \frac{q}{2}$ (see the illustration below for the case $q = 2$).

For $\lambda \in A\cap \mathbb{T},$ the closed range theorem ensures that $\mathcal{C}^*-\lambda I$ does not have closed range. In particular, $\mathcal{C}^*- \lambda I$ is not surjective for all $\lambda \in A\cap\mathbb{T}.$ Therefore, Theorem \ref{Resumão!} implies that $\mathcal{C}^*$ does not have the positive shadowing property.


\begin{center}
\begin{tikzpicture}[scale=2.2]

    \draw[->] (-1.5,0) -- (2.3,0);
    \draw[->] (0,-1.5) -- (0,1.5);

    \draw[thick, blue] (0,0) circle (1);

    \draw[thick, red] (1,0) circle (1);

    \fill (0,0) circle (0.02);

    \fill (1,0) circle (0.02);

    \fill (0.5,{sqrt(3)/2}) circle (0.02);
    \node[above right] at (0.5,{sqrt(4)/2}) {$\frac12+\frac{\sqrt3}{2}i$};

    \fill (0.5,{-sqrt(3)/2}) circle (0.02);
    \node[below right] at (0.5,{-sqrt(4)/2}) {$\frac12-\frac{\sqrt3}{2}i$};

    \node[blue] at (-1.3,0.5) {$|z|=1$};
    \node[red] at (2.5,0.5) {$|z-1|=1$};

\end{tikzpicture}
\end{center}
\end{example}

\begin{example}[Weighted composition operator]
If $\phi:\mathbb{D}\to \mathbb{D}$ and $\psi:\mathbb{D}\to \mathbb{C}$ are holomorphic maps, we define the weighted composition operator $W_{\psi, \phi}$ on $H^2$ by
\begin{align*}
W_{\psi, \phi}f=\psi\cdot  (f\circ \phi), \quad f\in H^2. 
\end{align*}
In general, such a map need not be bounded. A sufficient condition for the boundedness of $W_{\psi, \phi}$ is that $\psi$ be bounded on $\mathbb{D}$ (however $W_{\psi, \phi}$ may still be bounded even if $\psi$ is not). It is well known that, for each $a \in \mathbb{D}$, the reproducing kernel $k_a(z) = \frac{1}{1 - \overline{a}z}$ satisfies $W_{\psi, \phi}^{\dagger}k_a=\overline{\psi(a)}k_{\phi(a)}$ when $W_{\psi, \phi}$ is bounded on $H^2$. Indeed,

$$\langle f, W_{\psi, \phi}^{\dagger} k_a \rangle = \langle W_{\psi,\phi}f, k_a \rangle = \psi(a) f(\phi(a)) = \langle f, \overline{\psi(a)} k_{\phi(a)} \rangle \,\ \,\ \,\ \forall f \in H^2.$$
Therefore, if $W_{\psi, \phi}$ is bounded on $H^2$, $\phi(a)=a$ and $\psi(a) \in \mathbb{T}$ for some $a\in \mathbb{D}$ we obtain $W_{\psi, \phi}^{\dagger}k_a=\overline{\psi(a)}k_a$ and hence $N(W_{\psi, \phi}^{\dagger}- \overline{\psi(a)} I)\neq \{0\}.$ Thus $N(W_{\psi, \phi}^* - \psi(a)I) \neq \{0\}$.
By Theorem \ref{Resumão!}, $W_{\psi, \phi} \in \mathcal{B}(H^2)$ does not have the positive shadowing property.
\end{example}

\subsection{Paranormal operators} Recall that $T \in \BX$ is called paranormal if $\|Tx\|^2 \leq \|T^2x\| \|x\|$ for all $x \in \X$. The class of paranormal operators is quite broad. On a Hilbert space, for example, all normal, subnormal, and hyponormal operators are paranormal (see \cite{Kubruslky_2026} and the references therein). From the definition of paranormality it follows that, for each $n \in \mathbb{N}$,

\begin{align}\label{Basic relation of paranormality}
    \|T^n x \|^2 \leq \|T^{n + 1}x\| \|T^{n - 1}x\|
\end{align}
with the convention that $T^0 = I$. The first part of the following proof can be found in \cite[Theorem 27]{Bernardes-Cirilo}. We include the details for the sake of completeness.

\begin{theorem}\label{Main32}
    If $T \in \BX$ is paranormal and $T$ has the positive shadowing property, then $\sigma_{ap}(T) \cap \mathbb{T} = \emptyset$.
\end{theorem}
\begin{proof} Suppose, for the sake of contradiction, that $\sigma_{ap}(T) \cap \mathbb{T} \neq \emptyset$ and let $\lambda$ be an element in the intersection. Let $\delta > 0$ be the constant corresponding to $\varepsilon = 1$ in the definition of positive
shadowing for $T$. By the definition of $\sigma_{ap}(T)$ we can take $x \in \X$ with $\|x\| = 1$ and $\|Tx - \lambda x \| \leq \frac{\delta}{2}$. It is easy to check that if $y_n = 2 \lambda^n x$ then $(y_n)_n$ is a $\delta$-pseudo-orbit of $T$ and therefore there exists $y \in \X$ such that $\|T^ny - y_n\| \leq 1$ for all $n \in \mathbb{N}_0$. Since $\|y_n\| = 2$, we also have $1 \leq \|T^n y \| \leq 3$. 

It follows that $(z_n)_n$ where $z_n = \frac{n \delta}{3} T^n y$ is a $\delta$-pseudo-orbit and $\frac{n \delta}{3} \leq \|z_n\| \leq n \delta $. Let $z \in \X$ with $\| T^n z - z_n \| \leq 1$ for each $n \in \mathbb{N}_0$. Notice that 

\begin{align}\label{Paranormal superior}
\|T^n z\| \leq \|T^n z - z_n\| + \|z_n\| \leq 1 + n \delta \leq (1 + \delta) n  \,\ \,\ \,\ \forall n \in \mathbb{N}
\end{align}
and
\begin{align}\label{Paranormal inferior}
    \|T^n z\| = \|z_n - (z_n - T^n z) \| \geq \|z_n\| - \|z_n - T^nz\| \geq \frac{n\delta}{3} - 1 \,\ \,\ \,\ \forall n \in \mathbb{N}_0.
\end{align}

From equation (\ref{Paranormal inferior}), it follows that $\|T^nz \| \to \infty$ as $n \to \infty$. In particular, there exists $N \in \mathbb{N}$ such that if $n \geq N - 1$ then $\|T^n z\| > 0$.

To simplify the notation, we define $a_n := \|T^n z\|$ for each $n \geq N - 1$, and, $b_n := \frac{a_n}{a_{n - 1}}$ for each $n \geq N$. Equation (\ref{Basic relation of paranormality}) gives $b_{n} \leq b_{n + 1}$ for all $n \geq N$. 
If  $b_n \leq 1$ for all $n \geq N$ then $a_{n} \leq a_{n - 1} \leq ... \leq a_{N - 1} = \|T^{N - 1}z\|$ contradicting the fact that $a_n = \|T^n z\| \to \infty$ as $n \to \infty$. Therefore, there exists $n_0 > N$ such that $b_{n_0} > 1$ and since $(b_n)_{n \geq N}$ is nondecreasing, $b_{n_0} \leq b_n$ for $n \geq n_0$. For each $k > n_{0}$, equation (\ref{Paranormal superior}) gives

$$b_{n_0}^k a_{n_0} \leq  b_{k + n_0} b_{k - 1 + n_0} b_{k - 2 + n_0 } \ldots b_{n_0 + 1} a_{n_0} = a_{k + n_0} = \|T^{k + n_0} z\|  \leq  (1 + \delta) 2k$$
which gives a contradiction because $b_{n_0} > 1$ implies that $\lim\limits_{k \to \infty} \frac{b_{n_0}^k}{k} = \infty$.
\end{proof}

The following corollary generalizes \cite[Theorem 30]{Bernardes-Cirilo}. 

\begin{corollary}\label{Paranormals are SH-rigid}
   The family of paranormal operators is SH-rigid.
\end{corollary}
\begin{proof} 
Let $T$ be a paranormal operator with the positive shadowing property. By equation (\ref{aux1}), we have $\sigma(T) = \sigma_{p}(T^*) \cup \sigma_{ap}(T)$. The first assertion of Theorem \ref{Resumão!} gives $\sigma_{p}(T^*) \cap \mathbb{T} = \emptyset$, and by Theorem \ref{Main32} $\sigma_{ap}(T) \cap \mathbb{T} = \emptyset$. Thus $\sigma(T) \cap \mathbb{T} = \emptyset$ and the result follows.
\end{proof}

\begin{remark}
     The preceding corollary gives another way to deduce that the Cesàro operator on $\ell^2$ does not have the positive shadowing property by connecting classical results. Kriete and Trutt proved that $\mathcal{C}$ is subnormal \cite{KT_Cesaroissubnormal}. In particular, $\mathcal{C}$ is paranormal. Corollary \ref{Paranormals are SH-rigid} ensures that if $\mathcal{C}$ has the positive shadowing property, then $\mathcal{C}$ is hyperbolic. However, it is well known that $\sigma(\mathcal{C}) = \overline{D(1,1)}$ (\cite{Brown_Halmos_Shields_1965}; see also \cite[Theorem 5.5.1]{Book_Mashreghi_and_Ross}) and thus $\mathcal{C}$ does not have the positive shadowing property. Nevertheless, the argument in Example \ref{Cesaro não tem shadowing} is simpler.
\end{remark}

\subsection{Multiplication operators on the Hardy spaces} If $\phi \in H^{\infty}$ it is well known (and is not hard to check) that the operator $M_{\phi}: H^p \to H^p$ given by $M_{\phi}f = \phi f$ is a well-defined bounded linear operator, that is, $M_{\phi} \in \mathcal{B}(H^p)$. The operators $M_{\phi}$ are called the multiplication operators and are one of the most classical families of operators studied on $H^p$. The following result should be compared with \cite[Corollary 25 and Remark 26]{Pinto_2026}.

\begin{proposition}\label{MultiplicationH^p} If $1 \leq p \leq \infty$, then
$\mathcal{F} = \{ M_{\phi}:H^p\to H^p| \ \phi \in H^{\infty} \}$ is SH-rigid. 
\end{proposition}
\begin{proof}
    If $M_{\phi}$ has positive shadowing, Theorem \ref{Resumão!} ensures that $M_{\phi} - \lambda I = M_{\phi - \lambda}$ is surjective for every $\lambda \in \mathbb{T}$. Thus, $\phi - \lambda$ is never zero, which in turn implies that $M_{\phi - \lambda}$ is invertible. That means that $\sigma(M_{\phi}) \cap \mathbb{T} = \emptyset$, i.e., $M_{\phi}$ is hyperbolic.
\end{proof}

\begin{remark}\label{Multiplication x Composition}
   For $p = 2$, this result contrasts with the behavior of another well-studied family of operators on $H^2$: the composition operators. It follows from \cite[Proposition 3.5]{Shadowing_of_CO_onH2} that the family of composition operators is not SH-rigid. 
\end{remark}

\subsection{Complex symmetric operators}

The class of complex symmetric operators includes many familiar examples, such as normal operators (in the setting of separable Hilbert spaces), binormal operators (in Brown's sense), Hankel operators, finite Toeplitz matrices, compressed shift operators, and the Volterra integral operator \cite{Garcia_Mihai_CSMoperators}. We recall the definition of a complex symmetric operator.

\begin{definition}\normalfont
    A conjugation is a conjugate-linear operator $C: \Hil \to \Hil$ such that $C^2 = I$ and $\langle Cx, Cy \rangle = \langle y,x \rangle$ for all $x, y \in \Hil$. We say that $T\in \BH$ is complex symmetric if there exists a conjugation $C$ such that
\begin{align}\label{complexsym}
T=CT^{\dagger}C.
\end{align}
In this case, $T$ is also called $C$-symmetric.
\end{definition}

From \eqref{complexsym}, it follows that complex symmetric operators satisfy the following spectral symmetry property:
\begin{align}\label{complexsym2}
x \in N(T - \lambda I) \Longleftrightarrow  Cx \in N(T^{\dagger} - \overline{\lambda}I),
\end{align}
for all $\lambda \in \mathbb{C}.$

\begin{corollary}
    The family of complex symmetric operators is SH-rigid.
\end{corollary}
\begin{proof}
    Let $T \in \BH$ be a complex symmetric operator with the positive shadowing property. Fix $\lambda \in \mathbb{T}$. By Theorem \ref{Resumão!} $T - \lambda I$ is surjective and $N(T^* - \lambda I) = \{\mathbf{0}\}$. The relation between $T^*$ and $T^{\dagger}$ implies that $N(T^{\dagger} - \overline{\lambda}I) = \{\mathbf{0}\}$ (see also \cite[Proposition 1(2)]{Garcia_Mihai_CSMoperators}). From (\ref{complexsym2}) we obtain $N(T - \lambda I) = \{\mathbf{0}\}$. So $\lambda \in \rho(T)$, as required.
\end{proof}

\section{SH-rigid ideals}\label{section 4}

\subsection{The ideal of inessential operators and SH-rigidity}

In this subsection, we study the SH-rigidity of certain ideals of $\BX$ with particular emphasis on the ideal of inessential operators. We begin with the following corollary, which extends the analogous result, proved in \cite{Bernardes-Cirilo}, for the ideal $\mathcal{K}(\X)$.  

\begin{corollary}\label{inessential}
    $\mathcal{I}(\X)$ is SH-rigid.
\end{corollary}
\begin{proof}

Consider $T \in \mathcal{I}(\X)$ with the positive shadowing property and let $\lambda \in \mathbb{T}$. It is enough to show that $\lambda \in \rho(T).$ Theorem \ref{Resumão!} implies that $T - \lambda I$ is surjective. Since $T$ is inessential, $T - \lambda I$ is a Fredholm operator with index equal to $0$ which is the index of $\lambda I$. Thus

$$0 = i(T - \lambda I) = \dim  N(T - \lambda I) - \dim \sfrac{\X}{R(T - \lambda I)} = \dim  N(T - \lambda I).$$
Therefore, $T - \lambda I$ is injective. It follows that $\lambda \in \rho(T)$ as desired.
\end{proof}

\begin{corollary}
    Suppose that $\mathcal{I}(\X)$ is the unique maximal ideal of $\mathcal{B}(\X)$. Then every proper ideal of $\mathcal{B}(\X)$ is SH-rigid.
\end{corollary}
\begin{proof}
    It follows from the fact that in a unital Banach algebra every proper ideal is contained in a maximal ideal. 
\end{proof}

The hypothesis of the preceding corollary is satisfied by many Banach spaces. We discuss some examples below. If $\X = \ell^p$ ($1 \leq p < \infty$) or $\X = c_0$, it is known that the ideal of compact operators $\mathcal{K}(\X)$ is the unique nontrivial ideal and therefore it coincides with $\mathcal{I}(X)$  \cite{Russos_idealsonclassicspaces, Whitley_1964_strictlysingular}. In particular, $\mathcal{I}(\X)$ is maximal. Two more interesting examples from this perspective are given by $\X = Z_2$ and $\X = \ell^{\infty}$. In both cases, it holds that $\mathcal{I}(\X)$ is the unique maximal ideal and it does not coincide with $\mathcal{K}(\X)$. For $Z_2$ see \cite[Theorems 7.1, 7.3]{OpTheoryinZ2_2025}. For $\X = \ell^{\infty}$ we refer to \cite[p. 253]{Lausten_Loy} and \cite[Theorem 5.3]{Russos_idealsonclassicspaces}.



A natural next question whether there exists a \textit{proper} ideal, strictly containing $\mathcal{I}(\X)$ which is also SH-rigid. We postpone the question of whether $\BX$ is SH-rigid until Section \ref{section 5}.
The following statement holds vacuously due to the discussion in the last paragraph.

\begin{corollary} \label{lp c_0 Z_2} Let $1\leq p\leq\infty$ and suppose that $\X = \ell^p, \X = c_0$ or $\X = Z_2$.  If $\mathfrak{J}$ is a proper ideal such that $\mathcal{I}(\X) \subseteq \mathfrak{J}$ strictly then $\mathfrak{J} $ is not SH-rigid.\footnote{This result also holds if we omit the word \textit{proper} from the statement, as we will see in Section $5$.}
\end{corollary}

By Proposition \ref{SH-rigidity under canonical map}, one can check easily that the above corollary holds for every Banach space isomorphic to one of the spaces appearing in the statement. Concrete examples are given by $H^2 \simeq L^2[0,1] \simeq \ell^2$ (Riesz-Fischer theorem) and $L^{\infty}[0,1] \simeq \ell^{\infty}$ which is a classical result of Pe\l czy\'nski \cite{Pel_1958_lpequenoelgrande}.

We now investigate whether the preceding corollary extends to $\X = C[0,1]$ and $\X = L^p[0,1]$ for $p \in [1,2) \cup (2,\infty)$. To show that the question is nonvacuous in these cases, we first recall why $\mathcal{I}(\mathcal{X})$ is not maximal in these two cases (and therefore such examples are more interesting). 

Taking advantage of the fact that $\X = C[0,1]$ is a $C^*$-algebra, we can use \cite[Proposition 3.2, Lemma 3.6]{Ideais_em_B_deC*algebras} to obtain $\mathcal{I}(\X) = \mathcal{W}\mathcal{K}(\X)$. Combining the above result with \cite[Example 3.5]{Asplund_Operators} we deduce that \begin{align}\label{CK}
    \mathcal{I}(C[0,1]) = \mathcal{W}\mathcal{K}(C[0,1])
\end{align}
is not maximal. 

Consider now $1 \leq p < \infty$ and $p \neq 2$. A result of L. Weis \cite{Ideias_em_BL^p} ensures that 

\begin{align}\label{LP}
    \mathcal{I}(L^p([0,1])) = \mathcal{SS}(L^p([0,1]))
\end{align}

It is known that $\mathcal{SS}(L^p[0,1])$ is not a maximal ideal.  For $p \in (1,2)\cup(2,\infty)$ this can be found in the discussion of \cite[p. 103, 104]{Johnson_Schec_2021_BLp} and for $p = 1$ in \cite[p. 695, 696]{Pisier_Johnson_Schec_2021_BL1}. 

Thus, the existence of proper ideals strictly containing $\mathcal{I}(\X)$ when $\X = C[0,1]$ or $\X = L^p[0,1]$ for $p \in [1,2)\cup (2, \infty)$ is guaranteed. Is it possible that some of them are SH-rigid? Perhaps surprisingly the answer is no. To prove this fact, we begin with the following general criterion. It is enlightening to read it with Example \ref{exemplo com c_0(N)} in mind.

\begin{proposition}\label{general criteria to maximality}
    Let $\X$ and $\Z$ be Banach spaces and $\mathcal{Y}$ be a subspace of $\X$. Moreover, let $\mathfrak{J}  \subseteq \BX$ be an ideal. Suppose that:
    
    \begin{enumerate}[label=(\arabic*), font=\normalfont]
        \item $\mathcal{Y}$ is isomorphic to $\mathcal{Z}$.
        \item  There exists $T \in \mathcal{B}(\mathcal{Z})$ such that $T$ has the positive shadowing property but is not hyperbolic.
        \item There exists a projection $P: \X \to \mathcal{Y}$ of $\X$ onto $\Y$ and $P \in \mathfrak{J} $.
    \end{enumerate}
    It follows that $\mathfrak{J}$ is not SH-rigid.
\end{proposition}

\begin{proof}
Let $U: \mathcal{Y} \to \mathcal{Z}$ be an isomorphism and let $T \in \mathcal{B}(\mathcal{Z})$ be an operator as in the second item. Define $\tilde{T} = U^{-1} \circ T \circ U: \mathcal{Y} \to \mathcal{Y}$ and $S: \mathcal{X} = \mathcal{Y} \oplus N(P) \to \mathcal{Y} \oplus N(P)$ by $S = \tilde{T} \oplus 0_{\mathcal{B}(N(P))}$, that is, $S(y + a) = \tilde{T}(y)$. Notice that $S \in \BX$ and $PS = S$; since $\mathfrak{J}$ is an ideal, it follows that $S \in \mathfrak{J}$. Since $\tilde{T}$ is similar to $T$, $\tilde{T}$ has the positive shadowing property and is not hyperbolic. Now, \cite[Proposition 34]{Bernardes_Alfred_Shadowing2024} implies that $S$ has the positive shadowing property. Moreover, it is well known that $ \sigma(S) = \sigma(\tilde{T}) \cup \sigma(0_{N(P)})$ and therefore $S$ is not hyperbolic.
\end{proof}

In order to apply the last result, candidates for $\mathcal{Z}$ and $\mathcal{Y}$ are necessary.
For $C[0,1]$ we will use a result due to Pe\l czy\'nski that can be found in \cite{Albiac_Kalton_book_Banachspacetheory} and for $L^p(\mu) = L^p(\Omega, \Sigma, \mu)$ a similar result of L. Weis \cite{Ideias_em_BL^p} (whose versions for $p = 1$ and $p = \infty$ were previously known). 

\begin{theorem}\label{WK em C(K)} \normalfont \cite[Theorem 5.5.3]{Albiac_Kalton_book_Banachspacetheory}
    Suppose that $T: C(K) \to \X$ is a bounded linear operator, where $K$ is a compact Hausdorff. If $T$ fails to be weakly compact then there is a closed subspace $\Y$ of $C(K)$ isomorphic to $c_0$ such that $T_{|\Y}$ is an isomorphism.
\end{theorem}

\begin{theorem}\label{SS} \normalfont \cite[Theorem]{Ideias_em_BL^p}  If $T: L^p(\mu) \to L^p(\mu)$ (where $1 < p < \infty$) the following assertions are equivalent:
 \begin{enumerate}[label=(\arabic*), font=\normalfont]
        \item $T$ is strictly singular.
        \item There is no subspace $\mathcal{M} \subseteq L^p(\mu)$ isomorphic to $\ell^p$ or $\ell^2$, such that $\mathcal{M}$ and $T(\mathcal{M})$ are complemented in $L^p(\mu)$ and $T_{|\mathcal{M}}: \mathcal{M} \to T(\mathcal{M})$ is an isomorphism.
    \end{enumerate}
If $T: L^1(\mu) \to L^1(\mu)$ or $T: L^{\infty}(\mu) \to L^{\infty}(\mu)$ condition $(1)$ is equivalent to condition $(2a)$ and $(2b)$, respectively:
 \begin{enumerate}[label=(\arabic*), font=\normalfont]
        \item[(2a)] There is no subspace $\mathcal{M} \subseteq L^1(\mu)$ isomorphic to $\ell^1$, such that $\mathcal{M}$ and $T(\mathcal{M})$ are complemented in $L^1(\mu)$ and $T_{|\mathcal{M}}: \mathcal{M} \to T(\mathcal{M})$ is an isomorphism.
        \item[(2b)] There is no subspace $\mathcal{M} \subseteq L^{\infty}(\mu)$ isomorphic to $\ell^{\infty}$ such that $\mathcal{M}$ and $T(\mathcal{M})$ are complemented in $L^{\infty}(\mu)$ and $T_{|\mathcal{M}}: \mathcal{M} \to T(\mathcal{M})$ is an isomorphism.
 \end{enumerate}
\end{theorem}

   

 %

The next theorem is an application of Proposition \ref{general criteria to maximality} together with the two theorems above. For  clarity, we say that an ideal $\mathcal{I} \subseteq \BX$ is the largest SH-rigid ideal (of $\BX$) if $\mathcal{I}$ is SH-rigid and if any SH-rigid ideal of $\BX$ is contained in $\mathcal{I}$.

\begin{theorem}\label{SH rigidity in Lp and C[0,1]}
 Let $1 \leq p < \infty$ and suppose that $\X = L^p[0,1]$ or $\X = C[0,1]$. It holds that $\mathcal{I}(\X)$ is the largest SH-rigid ideal of $\BX$.
 
\end{theorem}


\begin{proof}
First, let $\X = C[0,1]$. Suppose, for the sake of contradiction, that $\mathcal{I}(\X)$ is not the largest SH-rigid ideal. Thus, we can consider $\mathfrak{J} \subseteq \BX$ an SH-rigid ideal and $T \in \mathfrak{J}$ such that $T$ is not inessential. By (\ref{CK}) it follows that $T$ is not weakly compact. By Theorem \ref{WK em C(K)} there exists a closed subspace $\Y$ of $C[0,1]$ isomorphic to $c_0$ such that the restriction $T_{|\Y}: \Y \to T(\Y)$ is an isomorphism. In particular, $T(\Y)$ is a closed  subspace of $\X$ isomorphic to $c_0$.

Since $C[0,1]$ is separable, by a consequence of Sobczyk's theorem \cite[Corollary 2.5.9]{Albiac_Kalton_book_Banachspacetheory} we have that $T(\Y)$ is a complemented subspace of $\X = C[0,1]$. Let $Q: \X \to T(\Y)$ be a projection onto $T(\Y)$ and let $i: \mathcal{Y} \to \X = C[0,1]$ be the canonical inclusion. Notice that the operator $\tilde{Q} =  i \circ (T_{|\Y})^{-1} \circ Q \in \BX$ is well defined and consider $P = \tilde{Q} \circ T \in \BX$.

\begin{center}
\begin{tikzpicture}[
    >=Stealth,
    node distance=0.5cm and 2cm,
    every state/.style={
        draw=none,
        minimum size=1cm,
        inner sep=2pt
    }
]

\node[state] (X) {$\X$};
\node[state, right=of X] (Y) {$\X$};
\node[state, right=of Y] (Z) {$T(\Y)$};
\node[state, below=of Z] (W) {$\Y$};
\node[state, below=of W] (H) {$\X$};

\path[->]
    (X) edge node[above] {$T$} (Y)
    (Y) edge node[above] {$Q$} (Z);

\path[->]
    (Z) edge node[right] {$(T_{|\Y})^{-1}$} (W)
    (W) edge node[right] {$i$} (H);

\path[->]
    (X) edge
    node[midway, sloped, below=5pt]
    {$P = i \circ (T_{|\Y})^{-1} \circ Q \circ T$}
    (H);

\end{tikzpicture}
\end{center}

Notice first that $P \in \mathfrak{J}$ since $\mathfrak{J}$ is an ideal and $T \in \mathfrak{J}$. Moreover, computations show that $P^2 = P$ and $P(\X) = \Y$ so that $P: \X \to \Y$ is a projection of $\X$ onto $\Y$. By Example \ref{exemplo com c_0(N)} $\mathcal{B}(c_0)$ admits an operator $T$ with the positive shadowing property but not hyperbolic. Since all the hypothesis of Proposition \ref{general criteria to maximality} are fulfilled, we conclude that $\mathfrak{J}$ is not SH-rigid.


 When $\X =L^p[0,1]$ for $1 \leq p < \infty$ we argue, again by contradiction, in a similar way. Repeating the argument, we can consider an SH-rigid ideal $\mathfrak{J} \subseteq \BX$ and $T \in \mathfrak{J}$ such that $T$ is not inessential. By (\ref{LP}) $T$ is not strictly singular. By Theorem \ref{SS} there exists a closed subspace $\Y$ of $L^p[0,1]$ isomorphic to $\ell^p$ or $\ell^2$ (for $1 \leq p < \infty$) such that $\Y$ and $T(\Y)$ are complemented in $L^p[0,1]$ and $T_{|\Y}: \Y \to T(\Y)$ is an isomorphism. We now argue as in the case $\X = C[0,1]$. Indeed, let $Q: \X \to T(\Y)$ be a projection onto $T(\Y)$ and define $\tilde{Q} =  j\circ (T_{|\Y})^{-1} \circ Q \in \BX$ where $j: \Y \to L^p[0,1]$ is the canonical inclusion. Define $P = \tilde{Q} \circ T \in \mathfrak{J}$ and note that $P: \X \to \Y$ is a projection onto $\Y$. Example \ref{exemplo com c_0(N)} supplies a nonhyperbolic operator with the positive shadowing property on $\mathcal{B}(\ell^p)$ or $\mathcal{B}(\ell^2)$, as appropriate. The conclusion follows again from Proposition \ref{general criteria to maximality}.

\end{proof}


It is known that for all $1 < p < \infty$ we have $H^p \simeq L^p[0,1]$ \cite[Proposition 2.c.17]{Lind_Tza_Classical_BS_II}. Thus, the following is a consequence of Proposition \ref{SH-rigidity under canonical map} and the above theorem.

\begin{corollary}\label{SH-rigid H^p}
    Let $\X =  H^p$ where $1 < p < \infty$. Then $\mathcal{I}(\X)$ is the largest SH-rigid ideal of $\BX$.
    
\end{corollary}



\section{Hopfian spaces and the SH-rigidity of \texorpdfstring{$\BX$}{B(X)}}\label{section 5}

Our goal in this section is to characterize the Banach spaces $\X$ for which $\BX$ is an SH-rigid family (which means that hyperbolicity and positive shadowing are the same concepts for \textit{all} operators $T \in \BX$). We also present some examples showing that this  property is satisfied by some infinite-dimensional Banach spaces. 

\subsection{Can \texorpdfstring{$\BX$}{B(X)} be SH-rigid?}

An immediate answer is yes, for example when $\X$ is a finite-dimensional Banach space (this follows, for example, from the fact that $\mathcal{I}(\X) = \mathcal{K}(\X) = \BX$ and from Corollary \ref{inessential}). To address the infinite-dimensional case, we recall the following  categorical concept.

\begin{definition} \normalfont
    A Banach space $\X$ is called Hopfian if every surjective operator $T \in \BX$ is also injective.
\end{definition}

Notice that all finite-dimensional Banach spaces are Hopfian. The relevance of Hopfian spaces becomes clear in the next result.

\begin{corollary}\label{Hopfian implies BX SH-rigid}
    If $\X$ is a Hopfian space, $\BX$ is SH-rigid.
\end{corollary}
\begin{proof}
    Let $T \in \BX$ with the positive shadowing property and consider $\lambda \in \mathbb{T}$. Theorem \ref{Resumão!} gives the surjectivity of $T - \lambda I$ and thus $T - \lambda I$ is injective because $\X$ is Hopfian. Therefore $\lambda \in \rho(T)$. We conclude that $T$ is hyperbolic.
\end{proof}

Recall that an infinite-dimensional Banach space $\X$ is called indecomposable if there are no closed infinite-dimensional subspaces $\mathcal{V},\mathcal{W} \subseteq \X$ such that $\X = \mathcal{V} \oplus \mathcal{W}$. We say that $\X$ is hereditarily indecomposable (HI for short) if every closed (infinite-dimensional) subspace of $\X$ is indecomposable. 
The following is a known result that can be found in \cite{Rancourt_2020_HI}.
\begin{theorem} \normalfont \cite[Theorem 3.3]{Rancourt_2020_HI}.
Let $\X$ be an HI space and let $\Z \subseteq \Y$ be (closed) subspaces of $\X$ with $\Z$ not necessarily infinite-dimensional. Suppose that either the inclusion $\Y \subseteq \X$ is strict or $\Z \neq \{0\}$. Then $\X$ is not isomorphic to $\sfrac{\Y}{\Z}.$
\end{theorem} 

It follows from this theorem that every HI space $\X$ is Hopfian. Indeed, if $T \in \BX$ is surjective then by the isomorphism theorem, $\sfrac{\X}{N(T)} \simeq \X$. Therefore, $N(T) = \{\mathbf{0}\}$ meaning that $T$ is injective. Thus we have the following particular instance of Corollary \ref{Hopfian implies BX SH-rigid}.

\begin{corollary}\label{B(HI) é rigido}
    If $\X$ is an HI space then $\BX$ is SH-rigid.
\end{corollary}

The first example of an HI space, $\X_{GM}$, was given by Gowers and Maurey in \cite{Gowers_Maurey_1993BT}. In the same article they showed that every operator on an HI space is a strictly singular perturbation of a multiple of the identity \cite[Theorem 18]{Gowers_Maurey_1993BT}. This very rigid operator structure of $\BX$ when $\X$ is HI was our initial guess to find an infinite-dimensional space where for every operator, positive shadowing implies hyperbolicity. \footnote{During the preparation of this paper, we became aware of the preprint \cite{Nilson_Bonilla_recente_2026}, which also establishes the result stated in Corollary \ref{B(HI) é rigido}. See \cite[Theorem 16]{Nilson_Bonilla_recente_2026}. Moreover, this preprint also has a separable version of Corollary \ref{Paranormals are SH-rigid} (see \cite[Corollary 14]{Nilson_Bonilla_recente_2026}) and a automorphic version of Proposition \ref{MultiplicationH^p} (see \cite[Corollary 51]{Nilson_Bonilla_recente_2026}).}

Notice that Corollary \ref{SH-rigid H^p}, Theorem \ref{SH rigidity in Lp and C[0,1]} and Example \ref{exemplo com c_0(N)} give us examples of spaces $\X$ for which $\BX$ is not SH-rigid. The general framework is the content of the next subsection.

\subsection{What the rigidity of \texorpdfstring{$\BX$}{B(X)} tells us about \texorpdfstring{$\X$}{X}}

Interestingly Corollary \ref{Hopfian implies BX SH-rigid} is optimal in the sense that if $\BX$ is SH-rigid then $\X$ must be Hopfian, i.e, the converse of Corollary \ref{Hopfian implies BX SH-rigid} holds. The hard work to prove it will be done in the next lemma which provides a sufficient condition for positive shadowing.

\begin{lemma}\label{Hardlemma}
    Let $Q \in \BX$. If there exists $\lambda \in (0,1)$ such that for all $y \in \X$ there exists $x \in \X$ with $Q(x) = y$ and $\|x\| \leq \lambda \|y\|$ then $Q$ has the positive shadowing property.
\end{lemma}

\begin{proof} 
 
 Fix $\varepsilon > 0$. Choose $\delta = \varepsilon(1 - \lambda)$ and let $(x_n)_n$ be a $\delta$-pseudo-orbit. If $e_n := Qx_n - x_{n + 1}$ then clearly $\|e_n\| \leq \delta$ for each $n \in \mathbb{N}_0$.

\vspace{0.2cm}

\textbf{Claim 1:} There exists a sequence $(v_j)_j \subseteq \X$ such that for each $j \in \mathbb{N}_0$, we have $Q^j v_j = e_j$ and $\|v_j\| \leq \lambda^j \delta$. 

\textit{Proof:} Choose $e_0 = v_0$. By the hypothesis there exists $v_1 \in \X$ such that $Qv_1 = e_1$ and $\|v_1\| \leq \lambda \|e_1\|$. 

The hypothesis applied to $e_2$ gives the existence of $v_2^{(1)} \in X$ such that $Q v_2^{(1)}  = e_2$ and $\|v_2^{(1)}\| \leq \lambda \|e_2\|$. Another application (now for $v_2^{(1)}$) ensures the existence of $v_2 \in X$ such that $Qv_2 = v_2^{(1)}$ and $\|v_2\| \leq \lambda \|v_2^{(1)}\|$. Therefore $\|v_2\| \leq \lambda^2 \|e_2\|$ and $Q^2v_2 = e_2$. Three applications of the hypothesis show the existence of $v_3^{(2)}$, $v_3^{(1)}$, $v_3$ satisfying 
$Qv_3^{(2)} = e_3$, $Qv_3^{(1)} = v_3^{(2)}$ and $Qv_3 = v_3^{(1)}$ with $\|v_3^{(2)}\| \leq \lambda \|e_3\|$, $\|v_3^{(1)}\| \leq \lambda \|v_3^{(2)}\|$ and $\| v_3\| \leq \lambda \|v_3^{(1)} \|$. 

Following this reasoning, for each $j \in \mathbb{N}_0$, we can construct $v_j^{(j - 1)}, v_j^{(j - 2)}, \ldots, v_j^{(1)}, v_j^{(0)} := v_j$  in such a way that $Qv_j^{(n)} = v_j^{(n + 1)}$ for each $n = 0, \ldots, j - 1$ (we define $v_j^{(j)} := e_j$). Moreover, $\|v_j^{(n)}\| \leq \lambda \|v_{j}^{(n + 1)}\|$. Therefore:
$$Q^jv_j = Q^{j - 1} v_j^{(1)} = Q^{j - 2}v_j^{(2)} = \ldots = Qv_j^{(j - 1)} = e_j$$
and
$$\|v_j\| \leq \lambda \|v_j^{(1)}\| \leq \lambda^2 \|v_j^{(2)}\| \leq \ldots \leq \lambda^{j - 1} \|v_j^{(j - 1)} \| \leq \lambda^j \|e_j\| \leq \lambda^j \delta.$$

\textbf{Claim 2:} Let $(v_j)_j$ be the sequence constructed in Claim 1. For each fixed $j \in \mathbb{N}_0$, we have  $\|Q^n v_j\| \leq \lambda^{j - n} \delta$ for all $n \leq j$.

\textit{Proof:}  If $n \leq j$ it follows from the construction above that $Q^nv_j = v_j^{(n)}$. Therefore

$$\|Q^nv_j\| = \|v_j^{(n)}\| \leq \lambda \|v_j^{( n + 1)} \| \leq \ldots \leq \lambda^{j - n}\|v_j^{(n + j - n)}\| =  \lambda^{j - n}\|e_j\|  \leq \lambda^{j - n} \delta.$$

\textbf{Claim 3:} For all $n \in \mathbb{N}_0$ with $n \geq 1$ we have $$\sum\limits_{j = 0}^{n - 1} Q^{n -1 }v_j = Q^nx_0 - x_n.$$
\textit{Proof:}  Recall that $Q^jv_j = e_j$ and $e_n = Qx_n - x_{n + 1}$ to obtain:
\begin{eqnarray*}
    \sum\limits_{j = 0}^{n - 1} Q^{n - 1}v_j & = & Q^{n - 1}v_0 +  Q^{n -1}v_1 +\ldots + Q^{n -1}v_{n - 2} + Q^{n - 1}v_{n - 1}  \\
    & = & Q^{n - 1}e_0 + Q^{n - 2} e_1 + \ldots + Qe_{n - 2} + e_{n - 1} \\
    & = & ( Q^{n}x_0 - Q^{n - 1}x_1 ) + (Q^{n - 1}x_1 - Q^{n - 2}x_2) + \ldots + \\ 
    && (Q^2x_{n - 2} - Qx_{n- 1}) + (Qx_{n - 1} - x_{n})\\
    & = & Q^{n}x_0 - x_n.
\end{eqnarray*}

\textbf{Claim 4:} There exists $z \in \X$ such that $\|Q^nz - x_n\| \leq \varepsilon$ for all $n \in \mathbb{N}_0$.

\textit{Proof:}  Consider $v = \sum\limits_{j = 0}^{\infty} v_j$ and note that, due to Claim 1, $v$ is an absolutely convergent series. Therefore, $v \in \X$ because $\X$ is Banach. Choose $w \in \X$ such that $Qw = v$ and $\|w\| \leq \lambda \|v\|$. Finally, define $z = x_0 - w$. For $n = 0$ we have $$\|Q^0z - x_0\| = \|z - x_0\| \leq \lambda \|v\| \leq \|v\| \leq  \left( \sum\limits_{j = 0}^{\infty} \lambda^j \right) \delta = \frac{\delta}{1 - \lambda} = \varepsilon.$$

For $n \geq 1$, using Claims $3$ and $2$ we obtain

\begin{align*}
    \|Q^nz - x_n\| & =  \left \|Q^{n} x_0 - Q^{n}w  - x_n \right\|  =  \left \|Q^{n} x_0 - Q^{n - 1}v  - x_n \right\| \\
    & \leq \left \|Q^{n} x_0 - \sum\limits_{j = 0}^{n - 1}Q^{n - 1}v_j - x_n \right\| + \left\| \sum\limits_{j = n}^{\infty} Q^{n - 1}v_j \right \| \\ 
    & = \|Q^nx_{0} - \left(Q^n x_0 - x_n \right) - x_n \| +  \left \| \sum\limits_{j = n}^{\infty} Q^{n - 1}v_j \right \| \\
    & \leq \sum\limits_{j = n}^{\infty} \lambda^{j - n + 1} \delta = \left( \sum\limits_{l = 1}^{\infty} \lambda^l \right) \delta < \frac{\delta}{1 - \lambda} = \varepsilon.
\end{align*}
Therefore $Q$ has the positive shadowing property.
\end{proof}

\begin{theorem}\label{BX rigid implies X Hopfian}
    If $\BX$ is SH-rigid then $\X$ is Hopfian.
\end{theorem}
\begin{proof}
 Suppose that $\X$ is not Hopfian. Let $T \in \BX$ be surjective but not injective. By the open mapping theorem $T(B_{\X}(\mathbf{0},1))$ is open; consider $s > 0$ such that $B_{\X}(\mathbf{0},s) \subseteq T(B_{\X}(\mathbf{0},1))$. Note that for any $y \in \X \setminus \{\mathbf{0}\}$, $2^{-1} s\|y\|^{-1}y \in B_{\X}(\mathbf{0}, s)$ and thus there exists $\tilde{x} \in B_{\X}(\mathbf{0}, 1)$ such that $T\tilde{x} = 2^{-1} s\|y\|^{-1}y$. Put $M = 2s^{-1}$ so that $T \tilde{x} = M^{-1} \|y\|^{-1} y$.

 Therefore, for any $y \in \X$ there exists $x \in \X$ such that $Tx = y$ and $\|x\| \leq M \|y\|$; indeed take $x = M \|y\| \tilde{x}$. Moreover, by \cite[Theorem 6.20]{Aliprantis_Abramovich_Optheory_2002} $0$ is an interior point of $\sigma(T)$; choose $r > 0$ such that $B(0,r) \subseteq \sigma(T)$ and choose $\mu \in \mathbb{C}$ such that $0 < |\mu| < \min\{r , M^{-1} \}$.

  Define $Q = \mu^{-1} T$. Observe that for any $y \in X$ there exists $x \in \X$ such that $Tx = \mu y $ and $ \| x \| \leq M \| \mu y\|$, i.e, $Qx = y$ and $\|x\| \leq M |\mu| \|y\|.$ Let $\lambda = M |\mu|$, by Lemma \ref{Hardlemma} and since $|\mu| < M^{-1}$ we deduce that $Q$ has the positive shadowing property. However,  $\sigma(Q) = \mu^{-1} \sigma(T)$ and since $\mu \in \sigma(T)$  (because $|\mu| < r$), we have $$\mu^{-1} \mu = 1 \in  \sigma(Q).$$
Thus $Q$ is not hyperbolic, a contradiction.
\end{proof}

Notice that the proof of Theorem \ref{BX rigid implies X Hopfian} shows how to construct an operator $Q$ with the positive shadowing property and not hyperbolic starting from \textit{any} operator $T \in \BX$ which is surjective but not injective. It also follows that $Q$ is a suitable multiple of $T$. Many of the classical Banach spaces are not Hopfian:

\begin{itemize}
    \item For $\X = c_0$ or $\X=\ell^p$ (where $1 \leq p \leq \infty$) the backward shift $B : \X \to \X$, $B(x_1, x_2, \ldots) = (x_2, x_3, \ldots)$ is surjective but not injective. 
    \item For $\X = H^p$ (where $1 \leq p \leq \infty$) the operator $Tf(z) = \frac{f(z) - f(0)}{z}$ is surjective but not injective.
    \item For $\X = L^p[0,1]$ the operator $Tf(t) = f(\frac{t}{2})$ is surjective but not injective. The same holds for $C[0,1]$.
    \item For $\X = Z_2$, consider the operator $T(y,x) = (By, Bx)$ where $B$ is the coordinate backward shift, acting on the respective sequence spaces. It is known that $T$ is a well-defined operator  (see \cite[p. 203]{OpTheoryinZ2_2025}). The operator $T$ is clearly not injective and the surjectivity follows from the fact that $S(y,x) =(Ry, Rx)$ where $R$ is the forward shift is a right inverse for $T$. Notice that $S$ is well defined for the same reason as $T$.
\end{itemize}

Thus, for all these spaces there exists $T \in \BX$ with the positive shadowing property and not hyperbolic. We point out that in Corollary \ref{lp c_0 Z_2} the word ``proper'' can now be omitted from the statement because $\BX$ is not SH-rigid in all the cases mentioned in the result. We also deduce that for  $\X = c_0$ , $\X = Z_2$  or $\X = \ell^p$ ( $1\leq p\leq\infty$ ) the ideal $\mathcal{I}(\X)$ is the largest SH-rigid ideal.

\begin{remark}
    Notice that all the spaces listed above are plausible candidates for the space $\Z$ in Proposition \ref{general criteria to maximality} because item (2) is automatically satisfied. This suggests that for other spaces it is possible to obtain similar results to those obtained in Section \ref{section 4} concerning ideals and SH-rigidity. 
\end{remark} 

Combining the last theorem with Corollary \ref{Hopfian implies BX SH-rigid} we obtain the promised characterization: 

\begin{corollary}\label{equivalência SH-Hopfian}
    The space $\X$ is Hopfian if and only if $\BX$ is SH-rigid.
\end{corollary}

%


Let us recall that every generalized hyperbolic operator has the positive shadowing property. The converse, however, remained an open problem for some years. 

Recently, two preprints published in ArXiv (\cite[Theorem 3.9]{2026_Messaoudietall} and \cite[Theorem A]{pituk2026resolving}) claimed to solve this problem (independently) on Banach spaces. They proved that there exists a Banach space $\X$ and $T \in \BX$ invertible with the shadowing property (and therefore with the positive shadowing property) such that $T$ is not generalized hyperbolic. Indeed, the Banach spaces were made explicitly in their proofs, being $\X = \ell^p$ (where $1 < p < \infty$, $p \neq 2$) in \cite{2026_Messaoudietall} and $\X = \sfrac{\ell^{\infty}}{c_0} \oplus_{1} \ell^1(\mathbb{N}, \ell^{\infty}) \oplus_{1} \sfrac{\ell^{\infty}}{c_0} \oplus_{1} \ell^1(\mathbb{N}, \ell^{\infty})$ in \cite{pituk2026resolving}.

We want to point out that Corollary \ref{equivalência SH-Hopfian} ensures that the analogous example on $\X$ is impossible when $\X$ is Hopfian because in these spaces every operator with the positive shadowing property is hyperbolic and therefore also generalized hyperbolic.

\section{Proper SH-rigid ideals strictly containing \texorpdfstring{$\IX$}{I(X)}}\label{section 6}

In Section \ref{section 4} we saw that for many Banach spaces the ideal of inessential operators cannot be contained strictly in an SH-rigid ideal, while in Section \ref{section 5} we saw that it is possible that $\BX$ is SH-rigid. The goal of this section is to show that the intermediate scenario is possible; more precisely, we will construct Banach spaces $\X$ such that $\mathcal{I}(\X)$ is strictly contained in a proper SH-rigid ideal.

We start with the following lemma, whose proof is elementary and follows from the ideal property of strictly singular operators \cite[Corollary 4.62]{Aliprantis_Abramovich_Optheory_2002} and from the fact that on $\ell^2$ the ideals of compact, strictly singular and inessential operators agree \cite{Russos_idealsonclassicspaces} \cite{Whitley_1964_strictlysingular}.

\begin{lemma}\label{lem:cross}
Suppose that the Banach space $\Z$ contains no closed subspace isomorphic to $\ell^2$. If $T: \ell^2 \to \Z$ and $S:\Z \to \ell^2$ are operators then both are strictly singular. Consequently,
 $ST \in \mathcal{K}(\ell^2)$ and $TS \in \mathcal{I}(\Z)$.
\end{lemma}


Given $\Z, \Y$ two Banach spaces, if $\X = \Z \oplus \Y$ with the sum norm, and $T \in \BX$ we can write $T$ in the matricial form

$$T =  \begin{pmatrix}A&B\\ C&D\end{pmatrix} $$
where
$$A: \Z \to \Z, \ A = p_{\Z} T i_{\Z}, \ A \in \mathcal{B}(\Z),$$
$$B: \Y \to \Z, \ B = p_{\Z} T i_{\Y}, \ B \in \mathcal{B}(\Y, \Z),$$
$$C: \Z \to \Y,  \ C = p_{\Y} T i_{\Z},  \ C \in \mathcal{B}(\Z, \Y),$$
$$D: \Y \to \Y, \  D = p_{\Y} T i_{\Y}, \  D \in \mathcal{B}(\Y),$$
$p_{\Z}: \X \to \Z$, $p_{\Y}: \X \to \Y$ are the projections and $i_{\Z}: \Z \to \X$, $i_{\Y}: \Y \to \X$ are the inclusions. This means that $T(z,y) = (Az + By, Cz + Dy)$. Notice also that if $B = C = 0$ then $T = A \oplus D$.

\begin{proposition}\label{An ideal stricly greater than I(X)}
Suppose that $\Z$ is an infinite-dimensional complex Banach space containing no closed subspace isomorphic to $\ell^2$. Set $\X= \Z \oplus \ell^2$, and define
\[
 \mathcal J_{\Z} =\left\{\begin{pmatrix}A&B\\ C&D\end{pmatrix}\in \BX:D\in \mathcal{K}(\ell^2) \right\}.
\]
Then $\mathcal J_{\Z}$ is an ideal with
$\mathcal{I}(\X)\subsetneq\mathcal J_{\Z} \subsetneq \BX$. Moreover, any SH-rigid ideal of $\BX$ is contained in $\mathcal{J}_{\Z}$.
\end{proposition}
\begin{proof}
Write $i_{\ell^2}:\ell^2 \to \X$ and $p_{\ell^2}: \X\to \ell^2$ for the canonical injection and projection. The map
\[
\Psi: \BX \longrightarrow \mathcal{B}(\ell^2)/ \mathcal{K}(\ell^2),\qquad
 \Psi(T)=p_{\ell^2} T i_{\ell^2} + \mathcal{K}(\ell^2)
\] 
is well defined and writing $T$ in matricial form, we have:
\begin{align}\label{matrix of operators}
    \Psi \left( \begin{pmatrix}A&B\\ C&D\end{pmatrix}  \right) = D + \mathcal{K}(\ell^2).
\end{align}
It is clear that $\Psi$ is linear, bounded and surjective. Moreover, $\Psi$ is multiplicative. Indeed, for $T_1,T_2 \in \mathcal{B}(\X)$ we have
$$T_1 T_2 =\begin{pmatrix}A_1 A_2 + B_1 C_2 & A_1 B_2 + B_1 D_2 \\  C_1 A_2 + D_1 C_2 & C_1 B_2 + D_1 D_2\end{pmatrix} $$
and Lemma \ref{lem:cross} implies that $C_1B_2 \in \mathcal{K}(\ell^2)$. Therefore
$$\Psi(T_1 T_2) = C_1 B_2 + D_1 D_2 + \mathcal{K}(\ell^2) = D_1 D_2 + \mathcal{K}(\ell^2) = \Psi(T_1)\Psi(T_2).$$
From (\ref{matrix of operators}) we deduce that $T \in N( \Psi)$ if and only if $D \in \mathcal{K}(\ell^2)$ and thus $N(\Psi) = \mathcal{J}_{\Z}$. It follows that $\mathcal{J}_{\Z}$ is an ideal of $\BX$.

Clearly $\J_{\Z} \subsetneq \BX$. To prove that $\mathcal{I}(\X) \subseteq \mathcal{J}_{\Z}$ consider $T \in \mathcal{I}(\X)$. Writing $T$ in the operator block form described before the proposition, suppose that $D \notin \mathcal{K}(\ell^2)$. There are $U,V \in \mathcal{B}(\ell^2)$ such that $UDV = I_{\ell^2}$ (see the proof of \cite[Theorem 4.2]{Conway_book_FA}). Since $I_{\ell^2} = UDV = U p_{\ell^2} T i_{\ell^2} V$, this would imply $I_{\ell^2} \in \mathcal{I}(\ell^2)$, a contradiction.
The strict inclusion $ \mathcal{I}(\X) \subsetneq \J_{\Z}$ follows from the fact that $I_{\Z} \oplus 0_{\ell^2} \in \J_{\Z}$ but $I_{\X} - (I_{\Z} \oplus 0_{\ell^2})$ has infinite-dimensional kernel.



Finally, let $\mathcal{I} \subseteq \BX$ be an SH-rigid ideal, and suppose that there is $T \in \mathcal{I} \setminus \mathcal{J}_{\Z}$. Let $D$ be its noncompact lower right-block and take $U, V \in \mathcal{B}(\ell^2)$ such that $I_{\ell^2} = UDV$. Then
\[
\begin{pmatrix}
    0 & 0 \\
    0 & I_{\ell^2}
\end{pmatrix} = \begin{pmatrix}
    0 & 0 \\
    0 & U
\end{pmatrix} T \begin{pmatrix}
    0 & 0 \\
    0 & V
\end{pmatrix} \in \mathcal{I}
\]
so that $\mathcal{I}$ contains all operators of the form
\[
0_{\BZ} \oplus S = \begin{pmatrix}
0 & 0 \\
0 & S
\end{pmatrix}
\]
with $S \in \mathcal{B}(\ell^2)$. Choose $S \in \mathcal{B}(\ell^2)$ which has positive shadowing but is not hyperbolic (see Example \ref{exemplo com c_0(N)}) to arrive at a contradiction; indeed, by \cite[Remark 42]{Bernardes_Alfred_Shadowing2024} $0_{\BZ} \oplus S$ has the positive shadowing property and $\sigma(0_{\BZ} \oplus S) = \sigma(0_{\BZ}) \cup \sigma(S) = \{0\} \cup \sigma(S) $ implies that $0_{\BZ} \oplus S \in \mathcal{I}$ is not hyperbolic.
\end{proof}

\begin{lemma}\label{lem:hopfian_iff_lower}
    Let $\Z$ be a Banach space. The following are equivalent:
    \begin{enumerate}
        \item[(a)] $\Z$ is Hopfian;
        \item[(b)] Every lower semi-Fredholm operator $T$ on $\Z$ is Fredholm and $i(T) \leq 0$.
    \end{enumerate}
\end{lemma}
\begin{proof}
(a) $\Rightarrow$ (b) Let $T$ be a lower semi-Fredholm operator on $\Z$. Write $\Z = T(\Z) \oplus F$, with $F$ finite-dimensional. If $\mbox{dim ker}(T) > \mbox{dim} \ F$, take a finite-rank operator $K : \Z \rightarrow F$ such that $K(N( T)) = F$. Necessarily $N(T) \cap N(K) \neq \{0\}$.

It follows that $T + K$ is surjective. Indeed, if $y + f \in \Z$ with $y \in T(\Z)$ and $f \in F$, take $x \in \Z$ such that $T(x) = y$ and $u \in N(T)$ such that $K u = f - K x$. Then $(T + K)(x + u) = y + f$. However, $N(T) \cap N(K) \subset N(T + K)$, which contradicts $\Z$ being Hopfian. The implication follows.

\medskip

\noindent (b) $\Rightarrow$ (a) This follows directly from the definitions.
\end{proof}

\begin{theorem}\label{A SH-rigid ideal stricly greater than I(X)}
    Under the hypotheses of Proposition \ref{An ideal stricly greater than I(X)}, the following are equivalent:
    \begin{enumerate}
        \item[(a)] $\Z$ is Hopfian;
        \item[(b)] $\mathcal{J}_{\Z}$ is SH-rigid;
        \item[(c)] $\mathcal{J}_{\Z}$ is the largest SH-rigid ideal of $\BX$.
    \end{enumerate}
\end{theorem}
\begin{proof}
(a) $\Rightarrow$ (b) Let $T = \begin{pmatrix}
    A & B \\
    C & D
\end{pmatrix} \in \mathcal{J}_{\Z}$ have positive shadowing. Theorem \ref{Resumão!} shows that if $\lambda \in \mathbb{T}$ then 
\[
\lambda I_{\X} - T = \begin{pmatrix}
    \lambda I_{\Z} - A & -B \\
    -C & \lambda I_{\ell^2} - D
\end{pmatrix}
\]
is surjective. Since $D$ is compact, we can choose a finit-rank operator $F \in \mathcal{B}(\ell^2)$ such that $\|D - F\| < |\lambda|$. The Neumann series implies that $E:= \lambda I_{\ell^2} - D + F$ is invertible. Consider
\[
M  = \lambda I_{\X} - T + \begin{pmatrix}
     0 & 0 \\
    0 & F
\end{pmatrix} = \begin{pmatrix}
    \lambda I_{\Z} - A & -B \\
    -C & \lambda I_{\ell^2} - D + F
\end{pmatrix} = \begin{pmatrix}
    \lambda I_{\Z} - A & -B \\
    -C & E
\end{pmatrix} 
\]
which is a perturbation of $\lambda I_{\X} - T$ by a finite-rank operator. Thus, according to \cite[p. 35]{Fredholm_book_Aiena}, $M$ is lower semi-Fredholm. Consider now the operator
\[
S = \lambda I_{\Z} - A - B E^{-1} C \in \BZ.
\]
We claim that $S$ is lower semi-Fredholm and $i(S) = i(M)$. Since $E$ is invertible, it follows by direct computations that
\[
M(\X)\cap(\Z\oplus\{0\})=S(\Z)\oplus\{0\}.
\]
Since $M(\X)$ is closed (because $M$ is lower semi-Fredholm), this identity implies that $S(\Z)$ is closed.

Consider the linear map
\[
\Phi:\Z/S(\Z)\longrightarrow \X/M(\X),
\qquad
\Phi(z+S(\Z))=(z,0)+M(\X).
\]
The preceding identity shows that $\Phi$ is well defined and
injective. Moreover, for every $(z,y)\in \X$ if we choose $\tilde{z} = z + BE^{-1}y \in \Z$ we deduce that
\[
\Phi(\tilde{z} + S(\Z)) = (z + BE^{-1}y,0) + M(\X) =  (z,y) + M(\X)
\]
where the last equality follows from $M(0, -E^{-1}y) = (BE^{-1}y, -y)$. Therefore, $\Phi$ is a linear bijection, so
\[
\dim\bigl(\Z/S(\Z)\bigr)
=
\dim\bigl(\X/M(\X)\bigr)
<\infty.
\]
This proves the claim. Finally, a computation shows that
\[
N(M)
=
\bigl\{(z,E^{-1}Cz):z\in N(S)\bigr\}.
\]
Hence the map
\[
\varphi: N(S)\longrightarrow N(M),
\qquad
\varphi(z) = (z,E^{-1}Cz)
\]
is surjective. Clearly, $\varphi$ is also linear, continuous and injective. Consequently,
\[
\dim N(S)=\dim N(M).
\]
Combining these equalities, we obtain
\[
\begin{aligned}
i(S)
&=\dim  N(S) -\dim\bigl(\Z/S(\Z)\bigr)\\
&=\dim N(M)-\dim\bigl(\X/M(\X)\bigr)\\
&=i(M).
\end{aligned}
\]

Since $\Z$ is Hopfian, by Lemma \ref{lem:hopfian_iff_lower} $S$ is Fredholm and $i(S) \leq 0$. Thus $i(\lambda I_{\X} - T) = i(M) = i(S) \leq 0$. Since $\lambda I_{\X} - T$ is surjective, we obtain that $\lambda I_{\X} - T$ is invertible, and thus $\sigma(T) \cap \mathbb{T} = \emptyset$.

\medskip

\noindent (b) $\Rightarrow$ (c) is a direct consequence of Proposition \ref{An ideal stricly greater than I(X)}, whereas (c) $\Rightarrow$ (b) immediately.

\medskip 

\noindent (b) $\Rightarrow$ (a) Given any $A \in \mathcal{B}(\Z)$, we consider $T = A \oplus 0_{\ell^2} = \begin{pmatrix}
    A & 0 \\
    0 & 0
\end{pmatrix} \in \mathcal{J}_{\Z}$. We already saw that if $A$ has positive shadowing then $T$ also has positive shadowing; moreover, $\sigma(A) \cup \{0\} = \sigma(T)$.  Therefore, if $\mathcal{J}_{\Z}$ is SH-rigid, it follows that $\mathcal{B}(\Z)$ is SH-rigid and by Corollary \ref{equivalência SH-Hopfian} $\Z$ is Hopfian.

\end{proof}

Now we show that, even though $\mathcal{I}(\X)$ is always SH-rigid, it may be very far from being the largest SH-rigid ideal of $\BX$. We will the space constructed by Gowers, in the solution of the hyperplane problem \cite{Gowers_Solution_to_HPP_1994}, which we denote by $G$. Recall that $G$ is reflexive \cite[Theorem 6.8]{terHorst_Lausten_G_is_reflexive} and is not isomorphic to any proper subspace (see \cite[Theorem 6.8]{terHorst_Lausten_G_is_reflexive} and \cite[Corollary 30]{Gowers_Maurey_1997}). That, in turn, implies that $G^*$ is Hopfian. 

Indeed, if $T \in \mathcal{B}(G^*)$ is surjective, it is well known that $T^* \in \mathcal{B}(G^{**})$ is bounded below and therefore $T^*: G^{**} \to G^{**}$ defines an isomorphism onto its (closed) image. If $J: G \to G^{**}$ is the canonical map we conclude that $(J^{-1} \circ T^* \circ J)(G)$ is a (closed) subspace isomorphic to $G$. It follows that $J^{-1} \circ T^* \circ J$ is surjective and therefore is an isomorphism. Finally, a computation shows that $(J^{-1} \circ T^* \circ J)^* = T$ showing that $T$ is also an isomorphism.

Let us explain also why $G^*$ contains no closed subspace isomorphic to $\ell^2$.  From \cite[Proposition 2.3]{Ferenczi_Rosendal_2012} and from \cite[Proposition 3.3]{Ferenczi_Rosendal_2009} we deduce that $G^*$ contains no minimal subspace. In particular, $G^*$ cannot contain a closed subspace isomorphic to $\ell^2$ because such a subspace would be minimal.



\begin{proposition}
    Let $\Z = G^*$ and $\mathcal{\X} = \Z \oplus \ell^2$. Let $\mathcal{J}_Z$ be as in Proposition \ref{An ideal stricly greater than I(X)}. Then $\mathcal{J}_Z$ is the largest SH-rigid ideal of $\BX$, and 
    \[
    \mathcal{J}_Z/\mathcal{I}(X) \cong \ell^{\infty}/c_0
    \]
    as Banach algebras.
    
\end{proposition}
\begin{proof}
    The first part follows from Theorem \ref{A SH-rigid ideal stricly greater than I(X)} and the above discussion. For the second, we claim first that $\mathcal{SS}(G) = \mathcal{I}(G)$. One inclusion is well known; for the reverse inclusion, recall that $G$ has an unconditional basis \cite{Gowers_Solution_to_HPP_1994} and that for any operator $T \in \mathcal{B}(G)$ we can write 
    \begin{align*}\label{T - diag + diag}
        T = T - \operatorname{diag } T +  \operatorname{diag} T
    \end{align*} 
    and $T - \operatorname{diag } T \in \mathcal{SS}(G)$ \cite[Theorem 29]{Gowers_Maurey_1997}. Therefore, if $T \in \mathcal{I}(G)$ then $\operatorname {diag } T \in \mathcal{I}(G)$ and by \cite[Lemma 8.2]{Lausten_2002} we deduce that $\operatorname{diag } T$ is approximable and thus, in particular, $T \in \mathcal{SS}(G)$. 
    
    Since $\mathcal{SS}(G) = \mathcal{I}(G)$, \cite[Corollary 8.3]{Lausten_2002} implies that
\[\mathcal{B}(G)/\mathcal{I}(G) \cong \ell^{\infty}/c_0
\]

Since $G$ is reflexive, $T \mapsto T^*$ is an anti-isomorphism between $\mathcal{B}(G)$ and $\mathcal{B}(G^*)$, which sends $\mathcal{I}(G)$ onto $\mathcal{I}({G}^*)$ as one can check using the definitions. Thus, we have a Banach algebra anti-isomorphism between $\mathcal{B}(G^*)/\mathcal{I}(G^*)$ and $\ell^{\infty}/c_0$. Since $\ell^{\infty}/c_0$ is commutative (and therefore coincides with its opposite algebra), we obtain
\[
\mathcal{B}(\Z)/\mathcal{I}(\Z) \cong \ell^{\infty}/c_0.
\]
    
    Let $\Psi : \mathcal{B}(\Z) \rightarrow \mathcal{J}_{\Z}/\mathcal{I}(\mathcal{X})$ be given by
    \[
    \Psi(A) = \begin{pmatrix}
        A & 0 \\
        0 & 0
    \end{pmatrix} + \mathcal{I}(\mathcal{X})
    \]
    We claim that $\Psi$ is a surjective algebra homomorphism such that $N(\Psi) = \mathcal{I}(\Z)$. It is easy to see that $\Psi$ is linear, multiplicative and continuous. Let $T = \begin{pmatrix}
        A & B \\
        C & D
    \end{pmatrix} \in \mathcal{J}_{\mathcal{Z}}$. Lemma $\ref{lem:cross}$ implies that $B$ and $C$ are strictly singular and since $D$ is compact, we deduce that 
    $$T - i_{\Z} A p_{\Z} = i_{\Z} B p_{\ell^2} + i_{\ell^2} C p_{\Z} + i_{\ell^2} D p_{\ell^2} \in \mathcal{I}(\X)$$
    showing that $\Psi$ is surjective.

     An application of the isomorphism theorem and the open mapping theorem implies the result through the following isomorphisms:
    
    \[
    \mathcal{J}_{\mathcal{Z}}/\mathcal{I}(\mathcal{X}) \cong   \mathcal{B}(\mathcal{Z})/\mathcal{I}(\mathcal{Z}) = \mathcal{B}(G^*)/\mathcal{I}(G^*) \cong \ell^{\infty}/c_0.
    \]
\end{proof}

We will show now that for every Banach space $\X$, $\BX$ contains a ``maximal" SH-rigid ideal. We say that $\mathcal{J} \subseteq \BX$ is a maximal SH-rigid ideal if $\mathcal{J}$ is an SH-rigid ideal and whenever $\mathcal{I} \subseteq \BX$ is an SH-rigid ideal and $\mathcal{J} \subseteq \mathcal{I}$ it holds that $\mathcal{J} = \mathcal{I}$. We do not require maximal SH-rigid ideals to be proper.

\begin{proposition}
    Let $\X$ be a Banach space. Then any SH-rigid ideal is contained in a maximal SH-rigid ideal.
\end{proposition}

To prove the above proposition, we recall from \cite[Corollary 5]{Cirilo-Gollobit} that the set of invertible operators in $\BX$ with the shadowing property is open. An immediate adaptation of the argument in their proof (basically replacing $\mathbb{Z}$ by $\mathbb{N}$) implies that the set of operators in $\BX$ with the positive shadowing property is open. We will use this fact to prove the following lemma:
\begin{lemma}
    Let $\mathcal{G}(\X)$ be the set of all operators on $\X$ for which positive shadowing and hyperbolicity are equivalent. Then $\mathcal{G}(\X)$ is closed in $\mathcal{B}(\X)$.
\end{lemma}
\begin{proof}
Notice first that $\mathcal{G}(\X) = A \cup B$ where $$A = \{T \in \BX \ | \ T \textrm{ does not have the positive shadowing property } \}$$ and $$B = \{T \in \BX \ | \ T \textrm{ is hyperbolic} \}.$$ If $T$ is in the norm-closure of $\mathcal{G}(\X)$ we can consider $(T_n)_n \subseteq \mathcal{G}(\X)$ such that $T_n \to T$ in the operator norm. If $T$ does not have the positive shadowing property we are done. If $T$ has the positive shadowing property, the discussion before the lemma implies the existence of $n_0 \in \mathbb{N}$ such that $T_n$ has the positive shadowing property for all $n \geq n_0$. Since $T_n \in \mathcal{G}(\X)$, it follows that $T_n$ is hyperbolic for $n \geq n_0$. Therefore, for each $\lambda \in \mathbb{T}$, the sequence $(T_n - \lambda I)_{n \geq n_0}$ is a sequence of invertible operators converging to $T - \lambda I$ which is surjective by Theorem \ref{Resumão!}. An application of \cite[Corollary 2.12] {Aliprantis_Abramovich_Optheory_2002} implies that $T - \lambda I$ is invertible. Thus $T$ is hyperbolic, implying that $T \in \mathcal{G}(\X)$.


\end{proof}

\begin{proof}[Proof of the Proposition 6.6.]
    Given an SH-rigid $\mathcal{J}_0$, consider the family
    \[
    \{\mathcal{J} \subset \mathcal{B}(X) : \mathcal{J} \mbox{ is an SH-rigid ideal and } \mathcal{J}_0 \subseteq \mathcal{J}\}.
    \]
    For a chain $C$ contained in this family, the set $\bigcup\limits_{\mathcal{J} \in C} \mathcal{J}$ is closed under addition, scalar multiplication and multiplication in the algebra $\BX$. Its closure is therefore an ideal of $\BX$. Notice that $\bigcup\limits_{\mathcal{J} \in C} \mathcal{J} \subseteq \mathcal{G}(\X)$. By the above lemma we conclude that 

    $$\overline{\bigcup\limits_{\mathcal{J} \in C} \mathcal{J}} \subseteq \overline{\mathcal{G}(\X)} = \mathcal{G}(\X)$$
    showing that $\overline{\bigcup\limits_{\mathcal{J} \in C} \mathcal{J}}$ is SH-rigid. The result follows from Zorn's lemma.
\end{proof}

However, a largest SH-rigid ideal need not exist. We will use a Banach space constructed by Gowers and Maurey \cite[Section 4.2]{Gowers_Maurey_1997}, denoted by $X_S = X_S(\mathbb{C})$. Let us recall the following properties:

\begin{itemize}
    \item $X_S$ is a Banach space with a Schauder basis $(e_j)_{j \geq 1}$ and the operators $S(e_j) = e_{j + 1}$ and $L(e_1) = 0$, $L(e_j) = e_{j - 1}$ are elements of $\mathcal{B}(X_S)$ \cite[Section 4.2]{Gowers_Maurey_1997} satisfying $\|L^k\| = \|S^k\| = 1$ for each $k \in \mathbb{N}$.
    \item For $a \in \ell^1(\mathbb{Z})$ the series
    $$\tau(a) = \sum\limits_{k = 0}^{\infty} a_k S^k + \sum\limits_{k = 1}^{\infty} a_{-k} L^k$$
    converges in operator norm and $\| \tau(a) \| = \|a\|_1$; this follows from \cite[Lemma 11]{Gowers_Maurey_1997}. Moreover, every operator $T \in \mathcal{B}(X_S)$ can be written as 

    \begin{align}\label{BackGround2}
        T = T - \tau(a) + \tau(a)
    \end{align}
    where $a \in \ell^1(\mathbb{Z})$ and $R = T - \tau(a) \in \mathcal{B}(X_S)$ is strictly singular (\cite[Lemma 11, Corollary 12]{Gowers_Maurey_1997}, \cite[Section 5]{Ferenczi_2023_nolargestideal}).

     \item There is a contractive, surjective algebra homomorphism $q: \mathcal{B}(X_S) \to \ell^1(\mathbb{Z})$ such that $q(\tau(a)) = a$ and $T - \tau(q(T))$ is strictly singular. Moreover, the map

     $$\Psi: \mathcal{B}(X_S) \to A(\mathbb{T}), \,\ \,\ \Psi(T)(z) = \sum\limits_{k \in \mathbb{Z}}(q(T))_k z^k$$
     is also a surjective algebra homomorphism, where $A(\mathbb{T})$ is the Wiener algebra \cite[p. 1060]{Ferenczi_2023_nolargestideal}.
    
    \item From \cite[Proposition 19]{Ferenczi_2023_nolargestideal} we know that for each $T \in \mathcal{B}(X_S)$, it holds that 
    \begin{align}\label{BackGround3}
        T \textrm{ is Fredholm if and only if } \Psi(T)(z) \neq 0 \textrm{ for all } z \in \mathbb{T}.
    \end{align}
\end{itemize}

\begin{lemma}\label{X_S properties}
    The set of Fredholm operators in $\mathcal{B}(X_S)$ is dense in $\mathcal{B}(X_S)$ and every surjective operator $T \in \mathcal{B}(X_S)$ is Fredholm.
\end{lemma}
\begin{proof}
    Given $T \in \mathcal{B}(X_S)$ write $R = T - \tau(a)$ for some $a \in \ell^1(\mathbb{Z})$. By the preceding decomposition, $R$ is strictly singular. From (\ref{BackGround2}) it follows that 
    $$T = R + \sum\limits_{k = 0}^{\infty} a_k S^k + \sum\limits_{k = 1}^{\infty} a_{-k} L^k.$$
    If
     $$T_N = R + \sum\limits_{k = 0}^{N} a_k S^k + \sum\limits_{k = 1}^{N} a_{-k} L^k$$
     it follows that $\|T - T_N\| \to 0$ as $N \to \infty$ and $\Psi(T_N)(z) = \sum\limits_{k = -N}^{N}a_k z^k =: p_N(z)$. It is known that $p_N(\mathbb{T})$ has empty interior (see, for example, \cite[Theorem 2.1 a)]{Trigo_Pol_has_image_with_empty_interior}). Therefore, for each $N \in \mathbb{N}$, we can choose $\lambda_N \in \mathbb{C}$ such that $|\lambda_N| \leq \frac{1}{N}$ and $\lambda_N \notin p_N(\mathbb{T})$; moreover $\lambda_N - p_N(z)= \Psi(\lambda_N I - T_N)(z) \neq 0$ for all $z \in \mathbb{T}$. By (\ref{BackGround3}) we deduce that $\lambda_N I - T_N$ is Fredholm. Clearly $T_N - \lambda_N I \to T$ as desired.

     Now, let $T \in \mathcal{B}(X_S)$ be surjective. By the first part, consider $T_n \to T$ where each $T_n$ is Fredholm. By \cite[Remark 1.54, d)]{Fredholm_book_Aiena} $T_n$ is lower semi-Fredholm and $i(T_n) = i(T)$ if $n$ is big enough. We conclude that $\dim N(T) = i(T) = i(T_n) < \infty$ which proves the assertion.

\end{proof}

\begin{theorem}
    Let $X_S$ be the Gowers-Maurey shift space. Then all proper ideals of $\mathcal{B}(X_S)$ are SH-rigid. Moreover, $\mathcal{B}(X_S)$ has no largest SH-rigid ideal.
\end{theorem}
\begin{proof}
Let $\J$ be a proper ideal of $\mathcal{B}(X_S)$ and suppose that $T \in \J$ has the positive shadowing property. Let $f = \Psi(T)$. Theorem \ref{Resumão!} together with Lemma \ref{X_S properties} implies that $\lambda I - T$ is Fredholm for all $\lambda \in \mathbb{T}$. By (\ref{BackGround3})  $\lambda - f(z) \neq 0$, which means that 

\begin{equation}\label{XS1}
    |f(z)| \neq 1 \textrm{ for all } z \in \mathbb{T}.
\end{equation}
Since $T \in \mathcal{J}$ and $\J$ is a proper ideal, $T$ is not Fredholm; indeed this follows from Atkinson's theorem \cite[Theorem 4.46, (2)]{Aliprantis_Abramovich_Optheory_2002}.  By (\ref{BackGround3}) there exists $z_0 \in \mathbb{T}$ such that $f(z_0) = 0$. The continuous function $|f|: \mathbb{T} \to [0,\infty)$ takes the value $0$ and the connectedness of $\mathbb{T}$ together with (\ref{XS1}) implies that $|f(z)| < 1$ for all $z \in \mathbb{T}$. For a fixed $\lambda \in \mathbb{T}$ and $0 \leq t \leq 1$ we have

$$|\Psi(\lambda I - t T)(z)| = |\lambda  - t f(z)| \geq |\lambda| - |t||f(z)| > 0$$
and thus by (\ref{BackGround3}) $\lambda I - t T$ is Fredholm. From \cite[Remark 1.54 d)]{Fredholm_book_Aiena} it follows that 

$$i(\lambda I -  T) = i(\lambda I) = 0$$
Therefore
$$0 = i(\lambda I - T) = \dim N(\lambda I - T) -  \dim \slfrac{X_S}{R(\lambda I - T)} = \dim N(\lambda I - T)$$
showing that $\lambda I - T$ is injective for all $\lambda \in \mathbb{T}$. We conclude that $T$ is hyperbolic.

The fact that $\mathcal{B}(X_S)$ is not SH-rigid follows from Corollary \ref{equivalência SH-Hopfian} because the left-shift $L \in \mathcal{B}(X_S)$ is surjective but not injective. Finally, let us show that $B(X_S)$ has no largest SH-rigid ideal. Define

$$\chi_{+}(A) = \Psi(A)(1) \,\ \,\ \,\ \,\ \chi_{-}(A) = \Psi(A)(-1), \,\ \,\ \,\ \,\ A \in \mathcal{B}(X_S)$$
and let $\J_+ = N(\chi_+)$, $\J_{-} = N(\chi_{-})$. Since $\Psi$ is an algebra homomorphism, it is not hard to check that the same holds for $\chi_+$ and $\chi_{-}$; thus $\J_{+}$ and $\J_{-}$ are ideals of $\mathcal{B}(X_S)$. They are proper because $I \notin \J_+ \cup \J_{-}$. By the previous part of the result, both are SH-rigid. But 
$$\Psi(I - S)(1) = 0, \,\ \,\ \,\ \,\ \Psi(I + S)(-1) = 0.$$
Thus $I - S \in \J_{+}$ and $I + S \in \J_{-}$. If there exists a largest SH-rigid ideal we conclude that $I$ is in that ideal, meaning that this ideal is $\mathcal{B}(X_S)$. That is impossible since $\mathcal{B}(X_S)$ is not SH-rigid.
\end{proof}

\section*{Declarations}

An initial version of this paper was prepared without the use of artificial intelligence. It contained, among other results, initial versions of a portion of the results presented in Sections 3 and 4. Thereafter, we used AI to explore further questions, develop proofs of new results, and refine our statements. We examined, adapted, and wrote the suggested results and arguments into their present form. In particular, Lemma 5.5, Theorem 5.6, and all results of Section 6 were obtained using AI. We also used AI to assist in reviewing the manuscript, conducting literature searches, and assessing the novelty of our results. The tools used were ChatGPT 6, 6.1 and 6.2. The authors take full responsibility for all mathematical claims, citations, and the final text.

\printbibliography

\end{document}